\documentclass[11pt,leqno]{amsart}
\usepackage[T1]{fontenc}
\usepackage{lmodern,amsmath,amssymb,mathtools}
\usepackage[expansion=false]{microtype}
\usepackage[a4paper,textwidth=154mm,top=26mm,bottom=26mm,headheight=14pt]{geometry}
\usepackage[hidelinks]{hyperref}
\hypersetup{pdftitle={Lossless subcritical decoupling for positively curved hypersurfaces},
            pdfauthor={Zhiqiang Wan, Kailong Yang}}

\makeatletter
\renewcommand{\@settitle}{\begin{center}\LARGE\bfseries\@title\par\end{center}}
\renewcommand{\section}{\@startsection{section}{1}{\z@}%
  {1.1\baselineskip \@plus 0.4\baselineskip}{0.55\baselineskip}%
  {\centering\normalfont\bfseries}}
\renewcommand{\subsection}{\@startsection{subsection}{2}{\z@}%
  {0.65\baselineskip \@plus 0.2\baselineskip}{-0.5em}%
  {\normalfont\itshape}}
\renewenvironment{abstract}{%
  \global\setbox\abstractbox=\vtop\bgroup
  \small\begin{list}{}{\leftmargin=3pc\rightmargin=3pc\parsep=0pt}%
  \item[]\centerline{\normalsize\bfseries Abstract}\medskip\par
  \noindent\ignorespaces}{\end{list}\egroup}
\makeatother

\newtheoremstyle{statement}{0.55\baselineskip}{0.55\baselineskip}
  {\itshape}{\parindent}{\normalfont\scshape}{.}{0.5em}{}
\theoremstyle{statement}
\newtheorem{thm}{Theorem}[section]
\newtheorem{prop}[thm]{Proposition}
\newtheorem{lem}[thm]{Lemma}
\newtheorem{cor}[thm]{Corollary}
\allowdisplaybreaks[1]
\newcommand{\R}{\mathbb R}
\newcommand{\T}{\mathbb T}
\newcommand{\E}{\mathbb E}
\newcommand{\ind}{\mathbf{1}}
\newcommand{\av}{\mathop{\rlap{\kern0.13em$-$}\int}\nolimits}
\DeclareMathOperator{\dist}{dist}
\DeclareMathOperator{\supp}{supp}

\title[Lossless subcritical decoupling]{Lossless subcritical decoupling\\
for positively curved hypersurfaces}
\author[Z. Wan]{Zhiqiang Wan}
\address{School of Mathematical Sciences, University of Science and
Technology of China, No.~96 Jinzhai Road, Baohe District, Hefei,
Anhui Province, China}
\email{ZhiQiang\_Wan576@mail.ustc.edu.cn}

\author[K. Yang]{Kailong Yang}
\address{National Center for Applied Mathematics in Chongqing,
Chongqing Normal University, Chongqing 401331, China}
\email{ykailong@mail.ustc.edu.cn}

\date{}

\begin{document}
\begin{abstract}
We prove scale-independent $\ell^2$ decoupling for compact $C^2$
hypersurfaces in $\R^{d+1}$ with positive definite second fundamental
form, for $d\geq2$ and $2<p<2+4/d$. This answers the question of
removing the subcritical scale loss raised by Bourgain and Demeter
in their 2015 Annals of Mathematics paper.
The main step is an estimate for caps whose gradients lie near
$M$ hyperplanes, with constant $O_\varepsilon(M^\varepsilon)$
independent of the number of scales. A partition in gradient space
and an overlap estimate for Fourier projections remove this loss.
As an application, we obtain lossless Strichartz estimates on
arbitrary flat tori of dimension $d\geq2$ throughout the subcritical
range, thereby settling the subcritical part of Bourgain's 1993
conjecture on the standard tori in these dimensions.
We also obtain lossless global-in-time endpoint Strichartz estimates
on waveguides in all product dimensions, with sharp dependence on
the periodic metric up to multiplicative constants.
\end{abstract}
\maketitle
\setcounter{tocdepth}{2}
\setcounter{secnumdepth}{3}
{\small\setlength{\baselineskip}{10.5pt}\tableofcontents}
\clearpage

\section{Introduction}

Let $S$ be a compact $C^2$ hypersurface in $\R^{d+1}$ with positive
definite second fundamental form. We allow patches with boundary
provided the local graphs extend across the boundary. The basic
examples are the unit sphere and the truncated paraboloid
\[
 \{(\xi,|\xi|^2):\xi\in[-1/2,1/2]^d\}.
\]
We use the Fourier transform with phase $-2\pi i(x\cdot\xi+t\tau)$.

Given $0<\delta\leq1$, choose $\delta^{1/2}$-separated points of $S$.
At each point take a box $\theta$ centered there, of length
$C_0\delta^{1/2}$ in each of $d$ orthogonal tangent directions and
$C_0\delta$ in the normal direction. Here $C_0$ is any fixed constant.
The decoupling problem goes back to Wolff's work on the cone
\cite{Wolff}. For elliptic hypersurfaces, Bourgain~\cite{Bmom}
obtained moment estimates for exponential sums by multilinear
restriction. Bourgain and Demeter~\cite[Theorem~1.1 and (3)]{BD15}
proved \eqref{decoupling} below with the additional factor
$C_\varepsilon\delta^{-\varepsilon}$. On page~353 they asked whether
one can take a constant independent of $\delta$ for $2<p<2+4/d$.

\begin{thm}\label{compact}
Let $d\geq2$ and $2<p<2+4/d$. For every such family of boxes and
all Schwartz functions with $\supp\widehat f_\theta\subset\theta$,
\begin{equation}\label{decoupling}
 \left\|\sum_\theta f_\theta\right\|_{L^p(\R^{d+1})}
 \leq C_{p,S,C_0}
 \left(\sum_\theta\|f_\theta\|_{L^p(\R^{d+1})}^2\right)^{1/2}.
\end{equation}
The constant is independent of $\delta$.
\end{thm}

At $p=2$ the assertion follows from bounded overlap. For the
parabola, Du~\cite[Theorem~1.1]{Du} obtained the full range
$2\leq p<6$. Our induction in dimension one will use a weighted
estimate only for $2<p<4$.

At the endpoint the constant for the paraboloid grows in every
dimension. Indeed, modulate a common bump of small Fourier radius by
$(k/(2N),|k/(2N)|^2)$, $k\in\{1,\dots,N\}^d$. Letting the radius
tend to zero for fixed $N$, periodic averaging and
\cite[Theorem~1.2, (1.8)]{Wei} give a lower bound
$c_d(\log N)^{1/(2+4/d)}$ for caps of width $(2N)^{-1}$.
Guth, Maldague and Wang~\cite[Theorem~1.1 and Appendix]{GMW}
obtained a polylogarithmic bound at $p=6$ for the parabola and
for normalized uniformly convex $C^2$ plane curves. For caps of width $N^{-1}$ the sharp losses in norm are
$(\log(2N))^{1/6}$ for the parabola and $(\log(2N))^{1/4}$ for the
paraboloid in $\R^3$, by Du~\cite[Theorem~1.1]{DuEnd} and Lai and
Xu~\cite[Theorem~1.1]{LX}, respectively. For another proof of the
latter upper bound see Oliveira and Ramos~\cite[Corollary~1.4]{OR}.

The definiteness assumption also has a geometric role. A patch containing a
line segment admits $\sim\delta^{-1/2}$ equally spaced centers
on that segment. Modulating a common bump with sufficiently small
Fourier support by these centers gives the Dirichlet kernel lower
bound $c_p\delta^{-1/4+1/(2p)}$ for the decoupling constant.
See \cite[Theorem~1.2 and the example preceding (30)]{BDhyp} for
quadratic hypersurfaces of mixed signature.

For the formulation in terms of Fourier restrictions, take a maximal
separated set and choose $C_0$ so that the concentric half boxes
cover the $\delta$-neighborhood of $S$. A smooth partition of unity
subordinate to the boxes then suffices. Indeed, normalize smooth
cutoffs equal to one on the half boxes by their sum on the neighborhood,
using a smooth extension of the reciprocal from $[1,\infty)$.
In the coordinates of any one box, only boundedly many cutoffs
occur and their derivatives are uniformly bounded, since neighboring
normals make an angle $O_S(\delta^{1/2})$. The resulting kernels have
bounded $L^1$ norms. Apply the multipliers to the corresponding
Fourier restrictions and use \eqref{decoupling}.
\subsection{Uniformly convex graphs}
Write $z=(x,t)\in\R^d\times\R$. We consider phases
$\phi\in C^2(\R^d)$ satisfying
\begin{equation}\label{hessian}
 0<\lambda I\leq D^2\phi(\xi)\leq\Lambda I
 \qquad(\xi\in\R^d).
\end{equation}
A cap of width $s$ centered at $c$ is the region
\begin{equation}\label{spec}
 \theta=\{(\xi,\tau):|\xi-c|\leq C_0s,\quad
                    |\tau-\phi(\xi)|\leq C_0s^2\}.
\end{equation}
For equal widths the centers are distinct points of a translate of
$s\mathbb Z^d$. We write $A\lesssim B$ for $A\leq CB$ and
$A\sim B$ if also $B\lesssim A$. Unless otherwise indicated, the
constants may depend on $d$, the exponents and the fixed parameters
in the support, curvature and weight conditions.

\begin{thm}\label{main}
Let $d\geq2$, $2<p<2+4/d$, and let $\phi$ satisfy \eqref{hessian}.
Then \eqref{decoupling} holds for any finite family of caps
\eqref{spec} of equal width, with constant $C_{p,d,C_0,\lambda,\Lambda}$.
There is no restriction on the common width or on the diameter of the
set of centers.
\end{thm}

Theorem~\ref{compact} follows from Theorem~\ref{main} by localization,
as we show at the beginning of Subsection~\ref{sec:prelim}. The point of
the latter formulation is that the bounds in \eqref{hessian} are
unchanged by parabolic rescaling.
\subsection{The weighted estimate}
It will be important to increase the exponent on a sum without
increasing the exponent on the individual summands. The following
weighted formulation allows us to do this, as shown in \eqref{extra}.
For refined estimates involving the number of wave packets meeting
a physical cube see \cite{GIOW}. Weighted refinements
with lower-dimensional frequency localization appear in
\cite[Theorem~1.2]{DORZ} and \cite{Kim}. Here each cap has its own
weight, and we use their sum in the integral on the left.

Consider a finite family of Schwartz functions $f_i$ with Fourier
supports in caps of centers $c_i$ and widths $s_i$. For each $i$
choose a positive measurable weight $W_i$ satisfying
\begin{equation}\label{tube}
 W_i(z+(y,u))\leq C W_i(z)
     (1+s_i|y+u\nabla\phi(c_i)|+s_i^2|u|)^B .
\end{equation}
The constants $C,B$ are fixed for the family. Thus $W_i$ is essentially
constant on translates of the tube dual to its cap.

For $1<q\leq a<2$ write
\[
 F=\sum_i f_i,\qquad W=\sum_i W_i,\qquad
 \mu_i=\left(\int\frac{|f_i|^{2a}}{W_i^{a-q}}\right)^{1/q}.
\]
Integrals are over $\R^{d+1}$ unless otherwise specified.
We omit zero summands. For a subfamily $E$ write $F_E,W_E$ for the
partial sums and $\mu(E)=\sum_{i\in E}\mu_i$ for its mass.
If we group caps in a cube $Q$, its mass $m_Q$ is the sum of the
masses of its members. We shall estimate the least constant $K$ in
\begin{equation}\label{ineq}
 \int_{\R^{d+1}}\frac{|F|^{2a}}{W^{a-q}}\leq K\left(\sum_i\mu_i\right)^q.
\end{equation}
We refer to $K$ as the integral constant. Replacing $(f_i,W_i)$ by
$(\sqrt{\rho}\,f_i,\rho W_i)$ multiplies each mass by $\rho$ and both
sides of \eqref{ineq} by $\rho^q$. For $q=a$ we have
$\mu_i=\|f_i\|_{2a}^2$.

\begin{prop}\label{uniform}
Let $d\geq1$ and $1<q\leq a<\min\{2,1+2/d\}$. For phases satisfying \eqref{hessian} and equal widths,
\eqref{ineq} holds with a constant independent of the number of caps,
their common width and the diameter of the set of centers.
\end{prop}

Taking $q=a=p/2$ gives Theorem~\ref{main}. We shall prove
Proposition~\ref{uniform} by induction on $d$.

\subsection{The role of hyperplanes}
We first consider the Fourier support of a squared modulus.
Let $(h,\tau)$ be the difference of two points on the graph above
a ball of radius $r$ centered at $c$. Then
\[
 |\tau-\nabla\phi(c)\cdot h|\lesssim r|h|.
\]
For $h\ne0$, all contributing velocities $\nabla\phi(c)$ lie
within $O(r)$ of the hyperplane $v\cdot h=\tau$. Thus the mass in a
strip controls the overlap at $(h,\tau)$.

A different hyperplane occurs when we multiply two separated sums.
The time frequency of the product determines one spatial component
to first order. We are led to decouple caps whose \emph{centers}
lie near a hyperplane. For the paraboloid the gradient map is a
dilation, so the two conditions are equivalent. For a general phase
we use two inductions. A hyperplane in velocity space allows us to
lower $d$ by taking a partial minimum of the phase. A hyperplane in
frequency space lowers the dimension of the plane containing the
centers up to their widths, with $d$ fixed.

\subsection{The auxiliary estimate}
For unequal widths suppose in addition that the cubes centered at
$c_i$ of side $s_i$ are pairwise disjoint members of one translated
dyadic grid. We take the cubes half open. The spatial projection of $\supp\widehat f_i$ must lie
in the corresponding cube at distance at least $\kappa s_i$ from
its boundary, with $\kappa>0$ fixed. This last condition will allow
us to use disjoint smooth cutoffs in Subsection~\ref{sec:widths}.

\begin{prop}\label{sparse}
Let $d\geq2$ and assume Proposition~\ref{uniform} in all lower dimensions
throughout its stated range. Let $1<q\leq a<\min\{2,1+2/d\}$. Suppose
there are $M$ affine hyperplanes in $\R^d$ such that each velocity
$\nabla\phi(c_i)$ lies within $C_1s_i$ of one of them. For every
$\varepsilon>0$, \eqref{ineq} holds with $K\leq C_\varepsilon M^\varepsilon$,
both for equal widths and, under the interior support assumption above,
for unequal widths.
\end{prop}

Even for $M=1$ the number of different widths can be arbitrarily
large. A loss in the smallest width in Proposition~\ref{sparse}
would persist in the conclusion of Theorem~\ref{main}.

\subsection{Outline of the proof}
The argument of Bourgain and Demeter~\cite[Sections~5 and~6]{BD15}
compares linear and multilinear estimates at successive scales.
Here we measure the growth of the integral constant in the number
$M$ of covering hyperplanes. This leaves the number of scales free.

Section~\ref{sec:preliminaries} develops the localization and rescaling
estimates. We then reduce the problem in dimension when the velocities
lie near a hyperplane and in the dimension of the spatial affine span
when the cap centers lie in a strip. These reductions, together with
the bilinear estimate in Subsection~\ref{pair}, will be used throughout
the proof.

The main argument occupies Section~\ref{sec:hyperplanes}. Assign one
covering hyperplane to each terminal cap. In a nested sequence of
frequency cubes count how many distinct labels remain. If the optimal
constant grew like a positive power of $M$ along a sequence, the count
would have to fall from $M^{1-o(1)}$ to one on almost every path. We
rule this out in Subsections~\ref{sec:records}--\ref{sec:late}. Where
the count changes by only a factor $M^{o(1)}$ over a suitable interval
of scales, we exploit Fourier overlap. Where it drops by a power on
every subinterval, we select one transverse tuple and iterate a
multilinear estimate. The decisive comparison in
Proposition~\ref{prop:two-depths} is
\[
 2\min\{1,1/(d(a-1))\}>1\qquad\text{for }1<a<1+2/d.
\]
Late drops are handled by the bilinear estimate of
Subsection~\ref{pair}. Subsection~\ref{sec:widths} passes from equal
to unequal widths.

In Section~\ref{lift} we pass from Proposition~\ref{sparse} to a
bound independent of the number of caps. A partition theorem of
Matou\v{s}ek~\cite{Mat} gives a union of $O_d(\sigma^{-d})$ hyperplanes
in velocity space. The distance to this union determines the width
at which we group each cap. At each high spatial frequency the
contributing groups have total mass at most $\sigma$. The gain
from Lemma~\ref{lem:overlap} then absorbs $M^\varepsilon$. At low
frequencies we use the bilinear estimate of Subsection~\ref{pair}.
We formulate the resulting estimate for two separated sums in
Proposition~\ref{prop:gain}.

\subsection{Strichartz estimates}
We give two applications in Section~\ref{sec:torus}. Equip
$\T=\R/\mathbb Z$ with Haar probability measure. For a real symmetric
positive definite $d\times d$ matrix $G$ write
\[
 M_G=\#\{k\in\mathbb Z^d:k^T Gk\leq1\}.
\]
These are precisely the integer frequencies with time frequency at
most one in absolute value.

\begin{cor}\label{cor:torus}
Suppose $d\geq2$ and $2<p<2+4/d$, or $d=1$ and $2<p\leq4$.
If $I$ is an interval of length one and at most $N$ of the
coefficients $a_k$ are nonzero, then
\begin{equation}\label{strichartz}
 \left\|\sum_{k\in\mathbb Z^d} a_k
   \exp\big(2\pi i(k\cdot y-t k^T Gk)\big)\right\|_{L^p(I\times\T^d)}
 \lesssim_{p,d} \min\{N,M_G\}^{1/2-1/p}
       \left(\sum_k|a_k|^2\right)^{1/2}.
\end{equation}
The dependence on $N$ and $G$ is sharp up to constants depending
only on $p$ and $d$.
\end{cor}

For $G\geq\rho I_d$ the constant depends only on $d,p,\rho$.
There is no condition on the diameter of the support, the largest
eigenvalue of $G$ or the arithmetic nature of its entries.

Bourgain~\cite[p.~119, (3.2)]{B} asked for a bound independent
of the frequency cutoff on the standard torus for $2<p<2+4/d$.
At the critical exponent, \cite[Theorem~2.4 and Remark~2.5]{BD15}
gives a factor $C_{\varepsilon,d,G}R^\varepsilon$ for frequencies
of size at most $R$. For earlier work on irrational tori see
Bourgain~\cite{Birr} and Guo, Oh and Wang~\cite{GOW}. Above the
critical exponent Killip and Vi\c{s}an~\cite[Theorem~1.1]{KV}
proved the scale-invariant bound on rectangular tori.

In the subcritical range Deng, Fan, Guo, Guo and Luo~\cite{DFGGL26}
treated $2<p<6$ in dimension one. Yang~\cite[Theorems~1.5 and~1.7]{Yang26}
proved the estimate on the square torus for $2<p<4$ and for rational
positive definite forms in dimension $d\geq2$ for
$2<p\leq2+2/d+\varepsilon_d$. In the latter result time is averaged
over a common period. For arbitrary real $G\geq\rho I_d$,
Wang~\cite[Theorem~1.1]{Wang} gave a uniform local estimate for
$2<p<2+2/d$.

At the endpoint one must distinguish the number $N$ of frequencies
from the radius $R$ of the frequency box. On the square torus
Herr and Kwak~\cite[Theorems~1.1 and~1.2]{HK} obtained the sharp
factor $(\log(2+N))^{1/4}$ and a uniform bound on intervals of
length comparable to $1/\log(2+N)$. The corresponding full-period
bound in dimension one, with exponent $1/6$, is due to
\cite[Corollary~1.2]{DFGGL26} and \cite[Theorem~1.2]{LY}.
In all dimensions Wei~\cite[Theorems~1.1 and~1.2]{Wei} deduced
the sharp factor $(\log(2+R))^{1/(2+4/d)}$ on the standard torus
from a single uniform subcritical estimate.

\subsection{The endpoint on waveguides}
Let $d=d_1+d_2$ with $d_1,d_2\geq1$. The observation underlying
Yang's transfer argument~\cite{Yang26} is that the critical exponent
on $\R^{d_1}\times\T^{d_2}$ satisfies
\[
 2+\frac4d<2+\frac4{d_2}.
\]
Thus Corollary~\ref{cor:torus} applies on the periodic factor.
The dependence on $M_G$ will give exactly the short-time bound
needed to add the Euclidean variables.

For a real symmetric positive definite $d_2\times d_2$ matrix $G$
and $0\leq j\leq d_1$, let $X_j=\R^j\times\T^{d_2}$ and set
\[
 U_j(t)f(x,y)=\sum_{k\in\mathbb Z^{d_2}}
   \big(e^{it\Delta_{\R^j}}\widehat f(\cdot,k)\big)(x)
   \exp\big(2\pi i(k\cdot y-t k^T Gk)\big),
\]
where the Fourier coefficients are taken in $y$. For $j=0$ only
the periodic evolution remains.

\begin{cor}\label{cor:waveguide}
Let $p=2+4/d$ and $q=2(d+2)/d_1$. For every $f\in L^2(X_{d_1})$ we have
\begin{equation}\label{wg-endpoint}
 \left(\sum_{\gamma\in\mathbb Z}
 \|U_{d_1}(t)f\|_{L^p([\gamma,\gamma+1)\times X_{d_1})}^q\right)^{1/q}
 \lesssim_{d_1,d_2} M_G^{1/(d+2)}\|f\|_{L^2(X_{d_1})}.
\end{equation}
If the Fourier support in $y$ is contained in a set of cardinality
$N$, one may replace $M_G$ by $\min\{N,M_G\}$. In both cases the
dependence on these parameters is sharp up to constants depending
only on $d_1$ and $d_2$.
\end{cor}

Hani and Pausader~\cite[Theorem~3.1]{HP} used a global mixed norm
of the form in \eqref{wg-endpoint} on $\R\times\T^2$ for $p>4$.
Barron~\cite{Barron} treated all product dimensions with an
arbitrarily small derivative loss at the endpoint. Barron, Christ
and Pausader~\cite[Theorem~1.1]{BCP} removed the loss on
$\R\times\T$ and asked for the analogous result in all dimensions.

In the standard metric Yang~\cite[Theorems~1.3 and~1.9]{Yang26}
proved the equivalence with the periodic estimate at the same
exponent and obtained \eqref{wg-endpoint} for $d_1\geq d_2$ and
$(d_1,d_2)=(1,2)$. The cases $(1,3)$ and $(2,3)$ singled out in
\cite[Questions~9.1 and~9.2]{Yang26} require the periodic exponents
$3$ and $14/5$, respectively.

Corollary~\ref{cor:waveguide} thus establishes lossless global-in-time
endpoint Strichartz estimates in all product dimensions
$d_1,d_2\geq1$, including the range $d_1<d_2$, for every real
symmetric positive definite periodic quadratic form $G$. In
particular, the result applies to irrational and nonrectangular
flat waveguides, with no arithmetic assumption on $G$.

\section{Preliminaries and dimensional reductions}\label{sec:preliminaries}
We first collect the localization and rescaling estimates, then establish
the reductions in dimension and in the dimension of the spatial affine
span. The separated-sums estimate will also be used in the final step
of the proof.

\subsection{Localization and preliminary estimates}\label{sec:prelim}

\subsubsection{Reduction to a graph}
In Theorem~\ref{main} one can allow boundedly many centers per grid
cube. Recenter the caps at the grid points, increase $C_0$ by a
fixed amount, and split into a bounded number of families. The
velocities change by $O(s)$, so the same observation applies to
\eqref{tube}. We use it only for estimates available for every
fixed choice of parameters.

\begin{proof}[Deduction of Theorem~\ref{compact} from Theorem~\ref{main}]
After a rigid motion a neighborhood of any point of $S$ is the graph
of a $C^2$ function with positive definite Hessian at the origin.
Write this function as $P+R$, where $P$ is its Taylor polynomial of
degree two at zero. For a fixed smooth cutoff $\chi$ equal to one on
the unit ball and supported in the ball of radius two,
\[
 \|D^2(\chi(\cdot/r) R)\|_\infty
 \lesssim\sup_{|\xi|\leq2r}|D^2 R(\xi)|=o(1)
 \quad(r\downarrow0).
\]
Here the estimates for $R$ and $\nabla R$ follow by integration from
zero. Thus $P+\chi(\cdot/r)R$, extended by $P$ outside the support,
satisfies \eqref{hessian} and agrees with the graph on a smaller patch.
Cover $S$ by finitely many such patches, each lying in a slightly
larger graph chart. For small $\delta$, projection to the tangent
coordinates gives boundedly many centers per cube of side
$\delta^{1/2}$. Taylor's formula puts each box in \eqref{spec} with
$s=\delta^{1/2}$ and a fixed enlargement. Apply Theorem~\ref{main}
on each patch and add the estimates. For $\delta$ bounded below there
are only boundedly many boxes.
\end{proof}

\subsubsection{Parabolic rescaling}
For a cube of side $s$ centered at $c$ remove the modulation
$\exp(2\pi i(c\cdot x+\phi(c)t))$ and use the coordinates
$(s(x+t\nabla\phi(c)),s^2t)$ for both functions and weights.
The phase in the new coordinates is
\[
 \phi_{c,s}(\xi)=\frac{\phi(c+s\xi)-\phi(c)-s\nabla\phi(c)\cdot\xi}{s^2}.
\]
Since $D^2\phi_{c,s}(\xi)=D^2\phi(c+s\xi)$, the class
\eqref{hessian} is invariant. A descendant has new center $(c_i-c)/s$
and width $s_i/s$, and its velocity becomes
$(\nabla\phi(c_i)-\nabla\phi(c))/s$. Hence \eqref{spec}, \eqref{tube}
and the covering condition in Proposition~\ref{sparse} are preserved.
The common Jacobian cancels in \eqref{ineq}. For a family on the unit
cube with the tangent plane at its center subtracted, all velocities
are bounded in terms of $d,\Lambda$.

We record a convention about constants. If a cube of side $s$
contains the cube of side $s_i$, then
\[
 |c_i-c|\leq\sqrt d(s-s_i)/2,\qquad
 s_i|y+u\nabla\phi(c_i)|\leq s|y+u\nabla\phi(c)|+C s^2|u|.
\]
Consequently the sum below the larger cube satisfies \eqref{spec}
with the same $C_0$ once $C_0\geq\sqrt d$. Its weight sum satisfies
\eqref{tube} with a fixed change of constants. In applying an
optimal constant recursively we keep the original parameters on
the terminal caps. Enlarged parameters are used only in estimates
already available for all fixed choices.
The following consequence of Taylor's formula will be used repeatedly.
If $|\xi_i-c|\leq C r$ and $|\tau_i-\phi(\xi_i)|\leq C s_*^2$ for
$i=1,2$, the difference $(h,\tau)=(\xi_1-\xi_2,\tau_1-\tau_2)$ satisfies
\begin{equation}\label{gradient-diff}
 |\tau-\nabla\phi(c)\cdot h|\lesssim r|h|+s_*^2 .
\end{equation}
This follows by integrating $\nabla\phi$ on the segment joining the
two spatial frequencies. The factor $|h|$ in the first term will
matter when $|h|$ is much smaller than $r$.

\subsubsection{Tube averages and local orthogonality}
We may take the weights in \eqref{ineq} to be smooth. Indeed,
convolution with a nonnegative smooth approximate identity of compact
support preserves \eqref{tube} with the same $C,B$. For each fixed
family the resulting weights are comparable to the original ones
at sufficiently small radii and converge almost everywhere to them.
By \eqref{tube} the reciprocals grow at most polynomially. Dominated
convergence on both sides of \eqref{ineq} therefore leaves the optimal
constant unchanged. This also justifies taking sections of the weights
at prescribed spatial points.

Let $P_i$ denote convolution with the probability kernel
\[
 C_Ls_i^{d+2}(1+s_i|y+u\nabla\phi(c_i)|+s_i^2|u|)^{-L},
\]
where $L>d+1+B$, so that $P_iW_i\lesssim W_i$. Write
\[
 T_i=P_i|f_i|^2,\qquad T=\sum_i T_i .
\]
Then $T_i$ satisfies \eqref{tube} with possibly different parameters.
A reproducing kernel in the coordinates $\xi-c_i$ and
$\tau-\phi(c_i)-\nabla\phi(c_i)\cdot(\xi-c_i)$ gives
$|f_i|^2\lesssim T_i$ by Cauchy--Schwarz.
For a sum $U=\sum_Q F_Q$ over groups, we write
$T_U=\sum_Q P_Q|F_Q|^2$, taking each average at the scale of the group.
A group may have positive mass and zero sum. Keep its mass in all
counts and omit the zero wave whenever positive weights are
required. Since the kernels are strictly positive, this convention
accounts for every vanishing tube average. We set $0/0=0$ in the
corresponding integrands.

Write $w_R$ for a probability kernel proportional to
$(1+|\cdot|/R)^{-L'}$ in the variables under consideration. We take
$L'$ sufficiently large after $L$. Convolution with a nonnegative
Schwartz probability kernel of Fourier width $1/R$ gives a comparable
kernel with compact Fourier support. Thus at equal widths $s$, for
each fixed time,
\[
 \av_{B(x,1/s)}|F(y,t)|^2\,\mathrm{d}y
 \lesssim\left(w_{1/s}*_x\sum_i|f_i|^2\right)(x,t)
 \lesssim T(x,t).
\]
For the first inequality majorize the ball average by such a
kernel. Only pairs of centers at distance $O(s)$ contribute, and
each center has boundedly many neighbors. For the second use
$|f_i|^2\lesssim T_i$ and \eqref{tube}. The same proof bounds
the absolute value of a smooth spatial low-frequency projection
of $|F|^2$ to $|h|\lesssim s$ by $CT$.

In particular, if $H\geq0$ is comparable on each spatial ball of
radius $1/s$, then $\int H|F|^2\lesssim\int HT$. If in addition
$H(x+y,t)\lesssim(1+s|y|)^C H(x,t)$, the first inequality and
Fubini give
\begin{equation}\label{local-orth}
 \int H|F|^2\lesssim\sum_i\int H|f_i|^2,
\end{equation}
on taking $L'>d+C$. Both assertions apply to sums over ancestor
cubes of a common width.

\subsubsection{Changing the exponent}
For $m_i>0$ with $\sum_i m_i\leq1$, H\"older's inequality gives
\begin{equation}\label{persp}
 \frac{(\sum_i X_i)^a}{(\sum_i W_i)^{a-q}}
 \leq \sum_i m_i^{1-q}\frac{X_i^a}{W_i^{a-q}}\qquad(X_i\geq0).
\end{equation}
In particular, if $\int |F_i|^{2a}/W_i^{a-q}\leq K m_i^q$ for the individual
groups and each $W_i$ satisfies \eqref{tube} for its group, then
\[
 \int\frac{(\sum_i P_i|F_i|^2)^a}{W^{a-q}}
 \lesssim\sum_i m_i^{1-q}\int\frac{|F_i|^{2a}}{W_i^{a-q}}\leq K.
\]
Indeed, by \eqref{tube} we have $P_i(W_i^{q-a})\lesssim W_i^{q-a}$
for $L>d+1+(a-q)B$. Jensen's inequality and Fubini remove the averages.

Next suppose that \eqref{ineq} holds for a given family at exponents
$A>a$ and $q$ with integral constant $K$, for the weight parameters used
below. Then
\begin{equation}\label{extra}
 \int\frac{|F|^{2A}}{T^{A-a}W^{a-q}}
 \lesssim K\left(\sum_i\mu_i\right)^q .
\end{equation}
Indeed, apply the assumed inequality with the weights
$V_i=(T_i^{A-a}W_i^{a-q})^{1/(A-q)}$. We have
$(\sum_i V_i)^{A-q}\leq T^{A-a}W^{a-q}$ by H\"older's inequality and
$|f_i|^{2A}/V_i^{A-q}\lesssim |f_i|^{2a}/W_i^{a-q}$ by the reproducing bound.

We shall apply \eqref{extra} to just one factor in a product. For
$d\geq2$ fix
\begin{equation}\label{raised-exponent}
 a<A<\min\{2,1+2/d,a/(2-a)\},\qquad
 \vartheta=\frac{a(A-a)}{2A(a-1)} .
\end{equation}
The numbers $a/(2A)$, $1/2-\vartheta/a$ and $\vartheta$ are positive
and sum to one. Thus H\"older's inequality gives
\begin{equation}\label{xyz}
\begin{aligned}
 \int\frac{|UV|^a}{W^{a-q}}
 &\leq
 \left(\int\frac{|U|^{2A}}{T_U^{A-a}W^{a-q}}\right)^{a/(2A)}
 \left(\int\frac{|V|^{2a}}{W^{a-q}}\right)^{1/2-\vartheta/a}\\
 &\hspace{2em}\cdot
 \left(\int\frac{T_U^{a-1}|V|^2}{W^{a-q}}\right)^\vartheta .
\end{aligned}
\end{equation}
The powers of $T_U$ cancel since $\vartheta(a-1)=a(A-a)/(2A)$.
Any positive function may be used in place of $T_U$.

We record how a mixed estimate rules out a splitting of the mass.
Suppose that $U,V$ have masses $m_1,m_2$ with $m_1+m_2\leq1$, and
that their integrals against $W^{q-a}$ at exponent $2a$ are at most
$K m_1^q,K m_2^q$, respectively. Then
\begin{equation}\label{sum}
 \int\frac{|U+V|^{2a}}{W^{a-q}}
 \leq K(m_1^q+m_2^q)
 +C_a K^{1-1/a}\left(\int\frac{|UV|^a}{W^{a-q}}\right)^{1/a}.
\end{equation}
Indeed, subtract the two pure powers, bound the remainder by
$C_a|UV|(|U|^{2a-2}+|V|^{2a-2})$ and apply H\"older. If both masses
stay bounded below and the mixed integral is $o(K)$, the right side
of \eqref{sum} is smaller than $K$ by a fixed proportion, since $q>1$.

\subsubsection{Fourier projection and overlap}
The overlap in the next lemma is measured by mass. It may be small
even at frequencies belonging to many of the supports.

\begin{lem}\label{lem:overlap}
Let $1<a<2$ and $\pi_i>0$, $\sum_i\pi_i\leq1$. Suppose the Fourier
multipliers $R_i$ have uniformly bounded symbols and are uniformly
bounded on $L^u$ for some $1<u<a$. If at almost every frequency the
sum of the $\pi_i$ over the nonzero symbols is at most $\eta$, then
\[
 \left\|\sum_i\pi_i R_i g_i\right\|_a^a
  \lesssim \eta^{(a-u)/(2-u)}\sum_i\pi_i\|g_i\|_a^a .
\]
\end{lem}
\begin{proof}
The triangle inequality gives the $L^u$ bound with $\eta$ replaced
by one. At each frequency $\zeta$, Cauchy--Schwarz gives
\[
 \left|\sum_i\pi_i\widehat{R_i g_i}(\zeta)\right|^2
 \lesssim\eta\sum_i\pi_i|\widehat g_i(\zeta)|^2 .
\]
By Plancherel the map $(g_i)\mapsto\sum_i\pi_i R_i g_i$ has norm
$O(\eta^{1/2})$ from $L^2(\pi\times \mathrm{d}z)$ to $L^2(\mathrm{d}z)$. Interpolate
with the $L^u$ bound and take the $a$th power.
\end{proof}

We use smooth cutoffs to $|\tau-\nabla\phi(c_i)\cdot h|\leq C s_i|h|$
supported in twice this cone. In the coordinates
$(h,(\tau-\nabla\phi(c_i)\cdot h)/s_i)$ the symbol is fixed, smooth
off the origin and homogeneous of degree zero. The multiplier bound
is uniform by conjugation and the Mihlin--H\"ormander theorem
\cite[Theorem~6.2.7]{Gra14}. A further smooth spatial high-pass
cutoff preserves the bound.

\subsection{The induction on dimension}\label{sec:base}

\subsubsection{The initial case}
We first prove Proposition~\ref{uniform} for $d=1$. We use the
Fourier support argument of Fefferman and C\'ordoba~\cite{Cordoba,Fefferman}.
Here a pair of caps carries the sum of the weights between their
two indices. Order the centers $c_i$ from left to right.
For $i\leq j$ write $y_0=(c_i+c_j)/2$ and $r=(c_j-c_i)/2$.
By Taylor's formula the Fourier support of $f_i f_j$ lies in
\[
 |\xi-2y_0|\lesssim s,\qquad
 |\tau-\phi(c_i)-\phi(c_j)-\phi'(y_0)(\xi-2y_0)|
       \lesssim s(s+r).
\]
Let $Q_{ij}$ have a real smooth symbol equal to one on this
parallelogram and supported on its double. Use the same cutoff in
the indicated coordinates after rescaling their widths to one.
These parallelograms have bounded overlap even after a fixed enlargement.
Indeed, put $\Phi(y,r)=\phi(y-r)+\phi(y+r)$. For $|y-y_0|\lesssim s$
we have $|\partial_y\Phi(y,r)-2\phi'(y_0)|\lesssim s+r$. Thus at any
point of the enlarged parallelogram,
\[
 |\tau-\Phi(\xi/2,r)|\lesssim s(s+r).
\]
Since $\partial_r\Phi(y,r)\geq 2\lambda r$ for $r\geq0$, any two
admissible values $r,r'$ satisfy
$\lambda|r^2-(r')^2|\lesssim s(s+r+r')$. This gives $|r-r'|\lesssim s$,
whether $r+r'\geq s$ or $r+r'<s$. Both centers are now determined
to within $O(s)$, which proves the overlap assertion.

Given positive weights $V_i$ satisfying \eqref{tube}, put
$V_{ij}=\sum_{i\leq k\leq j}V_k$ and $V=\sum_i V_i$. The order of
the centers enters through the estimate
\begin{equation}\label{interval-bessel}
 \sum_{i\leq j}\int V_{ij}|Q_{ij}g|^2\lesssim\int V|g|^2 .
\end{equation}
To see this, fix $k$ and restrict the sums to $i\leq k\leq j$.
For every such pair, $|\phi'(c_k)-\phi'(y_0)|\leq\Lambda r$.
Adding the box
\[
 |\xi|\leq s,\qquad |\tau-\phi'(c_k)\xi|\leq s^2
\]
to the parallelogram enlarges it by a bounded factor. Take an
$L^2$-normalized Schwartz window $\chi_k$ adapted to the dual box,
with Fourier support in the displayed box. Localize the adjoint sum
by translates of $\chi_k$ and apply Plancherel. The enlarged supports
have bounded overlap. Integrating in the translation against
$V_k^{-1}$ and using $V_k^{-1}*|\chi_k|^2\sim V_k^{-1}$ gives
\[
 \int V_k^{-1}\left|\sum_{i,j}Q_{ij}^*u_{ij}\right|^2
 \lesssim\sum_{i,j}\int V_k^{-1}|Q_{ij}^*u_{ij}|^2
 \lesssim\sum_{i,j}\int V_k^{-1}|u_{ij}|^2.
\]
The last inequality follows from the rapid decay of the kernels in
the dual coordinates, since
\[
 s|y+\phi'(c_k)u|+s^2|u|
 \lesssim s|y+\phi'(y_0)u|+s(s+r)|u|.
\]
Duality followed by summation in $k$ proves \eqref{interval-bessel}.

Take $V_i=(T_i^{2-a}W_i^{a-q})^{1/(2-q)}$. Interpolate
\eqref{interval-bessel} with the unweighted estimate by the theorem
of Stein and Weiss~\cite{SW}, using counting measure on pairs. Since
$0<2-q<1$, we obtain
\[
 \sum_{i\leq j}\int V_{ij}^{2-q}|Q_{ij}g|^2
 \lesssim\int V^{2-q}|g|^2 .
\]
Since $Q_{ij}^*(f_i f_j)=f_i f_j$, Cauchy--Schwarz and the bound
$|f_i|^2\lesssim T_i$ imply
\[
 |\langle F^2,g\rangle|^2
 \lesssim\left(\int\sum_{i\leq j}\frac{T_iT_j}{V_{ij}^{2-q}}\right)
             \int V^{2-q}|g|^2 .
\]
Now $V^{2-q}\leq T^{2-a}W^{a-q}$ by H\"older. Duality yields
\begin{equation}\label{fourth}
 \int\frac{|F|^4}{T^{2-a}W^{a-q}}
 \lesssim \int\sum_{i\leq j}\frac{T_iT_j}{V_{ij}^{2-q}}.
\end{equation}

At each physical point place consecutive intervals of lengths $V_i$
on the line, in the order of the centers. Let $g$ equal $T_i/V_i$ on
the $i$th interval and zero elsewhere. Points on the $i$th and $j$th
intervals are at distance at most $V_{ij}$ for $i\leq j$. By the
one-dimensional Hardy--Littlewood--Sobolev inequality~\cite[(1.1)]{FL},
\begin{align*}
 \sum_{i\leq j}\frac{T_iT_j}{V_{ij}^{2-q}}
 &\leq\iint |u-v|^{q-2}g(u)g(v)\,\mathrm{d}u\,\mathrm{d}v\\
 &\lesssim\left(\int g^{2/q}\right)^q
 =\left(\sum_i (T_i^a/W_i^{a-q})^{1/q}\right)^q .
\end{align*}
By Minkowski in $L^q$ and Jensen for the tube averages, the right
side of \eqref{fourth} is at most $C(\sum_i\mu_i)^q$.
On the other hand, local orthogonality gives
\[
 \int\frac{|F|^2T^{a-1}}{W^{a-q}}
 \lesssim\int\frac{T^a}{W^{a-q}}\lesssim\left(\sum_i\mu_i\right)^q ,
\]
where the last inequality follows from \eqref{persp} with
$m_i=\mu_i/\sum_j\mu_j$. Interpolating the fourth and second moments
with powers $a-1$ and $2-a$ cancels the powers of $T$. This proves
Proposition~\ref{uniform} for $d=1$.

\subsubsection{Two inductions}
Fix $d\geq2$ and $1<q\leq a<1+2/d$. Assume Proposition~\ref{uniform}
in all lower dimensions throughout its stated range.
For the induction within dimension $d$, suppose the centers lie
within $B_0s$ of an affine $d_0$-plane in $\R^d$. We prove
\eqref{ineq} successively for $d_0=0,\ldots,d$. For $d_0=0$ there
are boundedly many centers. We can assume $B_0\geq\sqrt d$, so this
condition passes to ancestors by the center estimate of
Subsection~\ref{sec:prelim}.

The two induction hypotheses serve different purposes. We use
dimension $d-1$ below when the velocities are close to a hyperplane.
In Lemma~\ref{lem:sep} we use the estimate for $(d_0-1)$-planes
in the same $\R^d$ when the centers lie in a strip.

\subsubsection{A hyperplane in velocity space}\label{sec:velocity}
For the paraboloid this is the usual reduction in the narrow case.
See \cite[Proposition~5.5]{BD15} and \cite[Lemma~3.3]{DZ}.
We check that it preserves both the thickness and the weights for
a general phase. Suppose the velocities lie within $C_1s$ of a
hyperplane. Rotate so
that $|\partial_d\phi(c_i)-\beta|\leq C_1s$. Projecting the graph
directly could introduce an error of order $s$. To retain thickness
$s^2$, shear first and project at the critical point of the last
variable. With $\xi=(\xi',\xi_d)$ put
\[
 \psi(\xi')=\min_{r\in\R}\{\phi(\xi',r)-\beta r\}.
\]
Uniform convexity gives a unique minimizer $r(\xi')$, determined by
$\partial_d\phi(\xi',r(\xi'))=\beta$. By the implicit function theorem
$r(\xi')$ is $C^1$ with $|\nabla r|\leq\Lambda/\lambda$. Thus
$\nabla\psi=\nabla_{\xi'}\phi(\xi',r(\xi'))$ and $\psi$ is $C^2$.
Differentiating once more gives
\[
 D^2\psi=\phi_{\xi'\xi'}-\phi_{\xi'r}\phi_{rr}^{-1}\phi_{r\xi'},
 \qquad
 v^T D^2\psi\,v
 =\min_{u\in\R}(v,u)^T D^2\phi\,(v,u),
\]
where the derivatives of $\phi$ are evaluated at the minimizer.
In particular $\lambda I\leq D^2\psi\leq\Lambda I$.

On the Fourier support of $f_i$ we have
$|\partial_d\phi(\xi)-\beta|\lesssim s$, whence
$|\xi_d-r(\xi')|\lesssim s$. Taylor's formula at the minimizer gives
\[
 |(\tau-\beta\xi_d)-\psi(\xi')|
 \leq |\tau-\phi(\xi)|+\tfrac12\Lambda|\xi_d-r(\xi')|^2\lesssim s^2 .
\]
Consequently, for fixed $y$ the functions $f_i(x',y-\beta t,t)$
have Fourier supports in caps of width $s$ for $\psi$ at $c_i'$.
There are boundedly many projected centers in each cube of side $s$,
since $|(c_i)_d-r(c_i')|\lesssim s$, the minimizer is Lipschitz
and the original centers are $s$-separated.
For an increment $(z',u)$ on the slice the original spatial
increment is $(z',-\beta u)$. Since
\[
 |\nabla_{\xi'}\phi(c_i)-\nabla\psi(c_i')|
       +|\partial_d\phi(c_i)-\beta|\lesssim s ,
\]
replacing the velocities costs only $O(s^2|u|)$ in the tube metric.
The restricted weights therefore satisfy \eqref{tube} in dimension
$d-1$. Recentering on a grid of side $s$ preserves these bounds,
and a bounded number of families suffices.

Apply Proposition~\ref{uniform} in dimension $d-1$ to each slice.
For example, the right side after taking the $q$th root and the
$L^q(\mathrm{d}y)$ norm is bounded by
\[
 C\sum_i\left(\int_{\R}\int_{\R^d}
  \frac{|f_i(x',y-\beta t,t)|^{2a}}{W_i(x',y-\beta t,t)^{a-q}}
                   \,\mathrm{d}x'\,\mathrm{d}t\,\mathrm{d}y\right)^{1/q}
 =C\sum_i\mu_i
\]
by Minkowski and the unit Jacobian of the shear. This proves
\eqref{ineq}. With $A$ as in \eqref{raised-exponent}, the same
argument at $(A,q)$ followed by \eqref{extra} gives the higher
moment for one velocity hyperplane.

\subsection{A bilinear estimate and reduction to a plane}\label{pair}

\subsubsection{Separated sums}
We shall use the following observation twice, first for $d_0<d$
and then in Section~\ref{lift} for $d_0=d$. In the former case one
must choose the direction of separation parallel to the plane.
We keep track of the dependence on the separation, since it
determines the gain in Proposition~\ref{prop:gain}.
\begin{lem}\label{lem:sep}
Let $1\leq d_0\leq d$. Assume \eqref{ineq} for equal-width families
in $\R^d$ with centers within a fixed multiple of their width of a
$(d_0-1)$-plane, for each fixed multiple. Consider two families of
caps of width $s_*\leq\ell$ with centers within $B_0s_*$ of the same affine
$d_0$-plane $L$. The centers of each family lie in a ball of radius
$C\ell$, with $C\geq1$, and the two balls have centers a distance
$D\geq10C\ell$ apart. Write $f,g$ for the sums of the waves and
$W_f,W_g$ for the respective weight sums. If each family has mass
one, then
\begin{equation}\label{sep}
 \int\frac{|fg|^a}{(W_f W_g)^{(a-q)/2}}
 \lesssim\left(1+\frac{\ell^2}{Ds_*}\right)^{a/2}.
\end{equation}
We may translate each sum together with its weight by an arbitrary
vector, independently of the other family.
\end{lem}

\begin{proof}
If $D\leq4B_0s_*$, each family has bounded cardinality, and the
result follows from the triangle inequality and Cauchy--Schwarz.
Otherwise, choose one center in each family and let $c,c'$ be their
orthogonal projections onto $L$. Then $|c-c'|\sim D$ and the
respective families lie within $O(\ell)$ of $c,c'$.

Let $\pi$ be the orthogonal projection onto the linear space parallel
to $L$ and put $\Delta=\nabla\phi(c')-\nabla\phi(c)$. By convexity,
\[
 \lambda|c'-c|^2\leq \Delta\cdot(c'-c)
       \leq |\pi\Delta|\,|c'-c|,\qquad
 |\Delta|\leq\Lambda|c'-c|.
\]
In particular $|\pi\Delta|\sim D$. Set $v=\pi\Delta/|\pi\Delta|$.
Collect the centers $\xi$ in the first ball for which
$i s_*\leq v\cdot(\xi-c)<(i+1)s_*$ and denote their sum by $F_i$.
Use $c'$ in the second ball and denote the corresponding sums by $G_j$.

In the coordinates $(x+\nabla\phi(c)t,t)$ the time frequency is
$\tau-\nabla\phi(c)\cdot\xi$. Modulate the two families so that
the images of $(c,\phi(c))$ and $(c',\phi(c'))$, respectively, lie
at the origin. This preserves absolute values. Put $b=Ds_*+\ell^2$.
For $(\xi,\tau)\in\supp\widehat F_i$ and
$(\xi',\tau')\in\supp\widehat G_j$ in these coordinates, we have
\begin{align*}
 v\cdot(\xi+\xi')&=(i+j)s_*+O(s_*),\\
 \tau+\tau'&=j s_*|\pi\Delta|+O(b).
\end{align*}
The first identity follows from the strip conditions. For the second,
Taylor's formula gives $\tau=O(\ell^2)$ and
$\tau'=\Delta\cdot\xi'+O(\ell^2)$. Now use $|\Delta|\lesssim D$,
$v\cdot\xi'=j s_*+O(s_*)$ and $|\xi'-\pi\xi'|\lesssim s_*$.

Fix the spatial coordinates perpendicular to $v$. In the two
remaining variables the Fourier supports of $F_iG_j$ lie in
rectangles of side lengths $O(s_*)$ and $O(b)$. Each enlarged
rectangle meets $O(b/(Ds_*))$ others. Indeed, the spatial frequency
determines $i+j$ up to $O(1)$ choices, while the time frequency
leaves $O(b/(Ds_*))$ choices for $j$, since $|\pi\Delta|\sim D$.

Take a nonnegative Schwartz probability kernel $\eta$ adapted to
the dual rectangle, with compact Fourier support and strictly positive
near the origin. We convolve in the two remaining variables.
Expanding the square and applying Cauchy--Schwarz
to the intersecting pairs gives
\begin{align*}
 \eta*|fg|^2
 &\lesssim\frac b{Ds_*}\sum_{i,j}\eta*|F_i G_j|^2\\
 &\lesssim\frac b{Ds_*}
 (P*\sum_i |F_i|^2)(P*\sum_j |G_j|^2).
\end{align*}
For the second inequality take the probability kernel
\[
 P(y,u)=c_{L'}s_* b(1+s_*|y|+b|u|)^{-L'} .
\]
Up to modulation each strip sum has bandwidths $O(s_*)$ and $O(b)$
in the two variables. A reproducing kernel
therefore gives
\[
 |F_i(z-(y,u))|^2
 \lesssim (1+s_*|y|+b|u|)^{L'}(P*|F_i|^2)(z),
\]
and likewise for $G_j$. The rapid decay of $\eta$ absorbs both
polynomial factors.

After the shear all velocities have size $O(D)$. Since $b\geq Ds_*$
and $D\geq s_*$, the tube metric in these variables is bounded by
$C(s_*|y|+b|u|)$. Thus the weights are comparable on translates of
the dual rectangle. Average the integrand of \eqref{sep} over a central
portion of this rectangle on which $\eta$ is bounded below by a
constant times the reciprocal of the area. Since $a/2\leq1$,
Jensen's inequality bounds the average of $|fg|^a$ by
$C(\eta*|fg|^2)^{a/2}$. Integrating and applying Cauchy--Schwarz,
then Jensen's inequality for $P$ and slow variation of the weights,
bounds the left-hand side of \eqref{sep} by
\begin{equation}\label{slices}
 C\left(\frac b{Ds_*}\right)^{a/2}
 \left(\int\frac{(\sum_i|F_i|^2)^a}{W_f^{a-q}}\right)^{1/2}
  \left(\int\frac{(\sum_j|G_j|^2)^a}{W_g^{a-q}}\right)^{1/2}.
\end{equation}

Return to the original coordinates. In the first family the
centers of strip $i$ lie within $(B_0+1)s_*$ of the affine
$(d_0-1)$-plane
\[
 L\cap\{\xi:v\cdot(\xi-c)=i s_*\}
\]
because $v$ is parallel to $L$. The same holds in the second family.
By the induction hypothesis on $d_0$ in this same dimension,
\[
 \int\frac{|F_i|^{2a}}{W_{F_i}^{a-q}}\lesssim m_i^q ,
\]
where $W_{F_i}$ and $m_i$ are the weight sum and mass of strip $i$.
Use these masses in \eqref{persp} and argue in the same way for
$G_j$ to bound both factors in \eqref{slices}. Independent
translations preserve the supports, weight conditions and masses.
\end{proof}

The following consequence allows us to stop the argument at an
intermediate width $h$.
\begin{lem}\label{lem:finer}
In Lemma~\ref{lem:sep} take $q=a$ and let $s_*\leq h\leq\ell$
satisfy $\ell^2\lesssim Dh$.
Suppose each family is grouped into ancestor cubes $H$ of side $h$
with sums $F_H$ and masses $m_H$. If
$\|F_H\|_{2a}^{2a}\leq K_1m_H^a$, then the right-hand side of
\eqref{sep} may be replaced by $C K_1$.
\end{lem}

\begin{proof}
Use $F_H$ as the individual waves at width $h$. Their Fourier
supports satisfy \eqref{spec} with a fixed enlargement and their
centers are within $O(h)$ of $L$. On each side
\[
 \sum_H\|F_H\|_{2a}^2\leq K_1^{1/a}\sum_Hm_H=K_1^{1/a}.
\]
The centers of the occupied cubes now lie in balls of radius
$(C+\sqrt d)\ell$. If $D<10(C+\sqrt d)\ell$, the assumption
$\ell^2\lesssim Dh$ gives $\ell/h=O(1)$, so there are boundedly
many cubes and the triangle inequality suffices. Otherwise apply
Lemma~\ref{lem:sep} at width $h$ after normalizing the new masses.
Restoring the two factors gives the claimed bound.
\end{proof}

\subsubsection{From separated sums to tube averages}

Let $U$ and $V$ be sums over two families of caps of width $\ell$.
On either side denote by $F_j,W_j,m_j$ the sum, weight and mass
below the $j$th cap. Assume on each side that $\sum_j m_j\leq1$,
$\sum_j W_j\leq W$ and that $W_j$ satisfies \eqref{tube} at width
$\ell$. We wish to use Lemma~\ref{lem:sep} to estimate
\[
 \int\frac{(T_U T_V)^{a/2}}{W^{a-q}} .
\]
Whenever Lemma~\ref{lem:sep} applies to two groups, its bound
holds for arbitrary translates of the groups together with their
weights. To use this observation, write
\[
 T_U(z)=\sum_j m_j\int
       \left|\frac{F_j(z-y)}{\sqrt{m_j}}\right|^2 P_j(y)\,\mathrm{d}y ,
\]
where $P_j(y)$ denotes the kernel of $P_j$. The coefficients $m_j$
arise from normalizing each group to have mass one. Indeed, by
\eqref{ineq} this amounts to dividing its waves by $\sqrt{m_j}$
and their weights by $m_j$.
Write $\E_1$ for integration against $m_jP_j(y)\,\mathrm{d}y$ summed
over $j$ on the first side, and $\E_2$ for the same operation on
the second side. For the corresponding translates $G_i,w_i$ of
these normalized pairs we have
\[
 \E_1|G_1|^2=T_U,\qquad \E_2|G_2|^2=T_V,\qquad
 \E_i w_i=\sum_j P_j W_j\lesssim W .
\]
Here the last sum is over the $i$th family.

Even in the unweighted case, averaging \eqref{sep} directly gives
an estimate for a smaller quantity. Since $a<2$ and the averaging
measures have mass at most one, we have
\[
 (\E_1|G_1|^a)(\E_2|G_2|^a)\leq (T_UT_V)^{a/2}.
\]
We interpolate the estimate for the product with the $2a$-moment
of each factor. We give the argument for $r$ factors as we shall
use it with $r=d+1$ in Proposition~\ref{prop:transverse}.

\begin{lem}\label{lem:sample}
Let $r\geq2$ be an integer. For $1\leq i\leq r$ let $\E_i$ denote
integration against a finite positive measure in an auxiliary variable.
Let $G_i$ and $w_i>0$ be jointly measurable functions of this
variable and $z$, with $\E_i w_i\leq W$, where $W>0$. Put
\[
 Z_i=\left(\frac{|G_i|^{2a}}{w_i^{a-q}}\right)^{1/r},
 \qquad \gamma=\frac{q-1}{r-1}.
\]
If $\E_i\int Z_i^r\leq K$ for each $i$, then
\begin{equation}\label{sample}
 \int\frac{\prod_{i=1}^r(\E_i|G_i|^2)^{a/r}}{W^{a-q}}
 \leq K^{1-\gamma}
       \left(\int\prod_{i=1}^r\E_i Z_i\right)^\gamma .
\end{equation}
When $q=a$ we omit the weights.
\end{lem}

\begin{proof}
Since $r\gamma+1-\gamma=q$, H\"older's inequality gives
\[
 (\E_i|G_i|^2)^{a/r}
 \leq(\E_i Z_i)^\gamma(\E_i Z_i^r)^{(1-\gamma)/r}
               (\E_i w_i)^{(a-q)/r}.
\]
Multiply over $i$, divide by $W^{a-q}$ and apply H\"older once
more in the physical variables.
\end{proof}

Returning to $U,V$, suppose $\int |F_j|^{2a}/W_j^{a-q}\leq K m_j^q$
and that \eqref{sep} holds with bound $D_0$ for every pair of
normalized translates from opposite families. Then
\begin{equation}\label{pair-average}
 \int\frac{(T_U T_V)^{a/2}}{W^{a-q}}\lesssim D_0^{q-1} K^{2-q}.
\end{equation}
Indeed, for $r=2$ we have $\E_i\int Z_i^2\leq K$. By Fubini,
$\int(\E_1 Z_1)(\E_2 Z_2)$ is the average of the integrals in
\eqref{sep}, hence is bounded by $D_0$. Apply \eqref{sample}
with a constant multiple of $W$ in place of $W$. The same argument
applies to any probability kernels for which $\sum_j P_jW_j\lesssim W$
on each side.

\subsubsection{Separation at a mass scale}\label{sec:split}
Fix $d_0$ and the parameters in the plane condition of
Subsection~\ref{sec:base}. Let $K$ be the best integral constant
for families of at most $N$ terminal caps of equal width, uniformly
over the phases and planes. It is finite by the triangle inequality.
If the desired assertion fails, $K\to\infty$ along a sequence.
Choose examples of mass one and terminal width $s_*$ attaining
at least $(1-o(1))K$. The largest terminal mass tends to zero.
Indeed, removing one summand of mass $\mu_i$ gives
\[
 (1-o(1))K^{1/(2a)}
 \leq \mu_i^{q/(2a)}+K^{1/(2a)}(1-\mu_i)^{q/(2a)}
\]
by the triangle inequality in $L^{2a}(W^{q-a})$.

Let $s$ be the smallest radius of a ball containing at least half the
mass of the terminal centers. The grid spacing implies
$s/s_*\to\infty$. Partition frequency space by a randomly
translated grid of side $s/(10\sqrt d)$ and discard centers at
distance less than $\kappa_0s$ from a grid boundary. By averaging
over translations we can arrange that the discarded mass is at most
$C_d\kappa_0$. The ball containing half the mass meets only a bounded
number of grid cubes. For $\kappa_0$ sufficiently small, one of these
cubes contains a retained family $U$ of mass at least $c_d>0$.
Its mass is at most $1/2$ by the minimality of $s$. Denote the remaining
retained family by $V$. The two families are separated by at least
$\kappa_0s$, with no upper bound required on the diameter of $V$.
We may use the original total weight $W$ throughout.

It suffices to prove
\begin{equation}\label{mixed}
 \int\frac{|UV|^a}{W^{a-q}}=o(K).
\end{equation}
Indeed, both retained masses are bounded below uniformly for small
$\kappa_0$. Thus \eqref{sum} leaves a fixed deficit. The discarded
part has integral at most $K(C_d\kappa_0)^q$, which gives a
contradiction by the triangle inequality if $\kappa_0$ is small enough.

We shall also need the following estimate. Let $U,V$ be sums over
disjoint subfamilies of a family of at most $N$ terminal caps as
above, of total mass one and total weight $W$. We require only
that the two sets of centers be separated by at least $\kappa_0s$,
where $0<\kappa_0\leq1$.
Suppose $\ell=(ss_*)^{1/2}\leq c\kappa_0s$, where $c$ is sufficiently
small. Group the centers in $U$ and $V$ separately into sets of
diameter $O(\ell)$, using a spatial frequency grid of side
$\ell$ for $V$. Use the usual tube averages at width $\ell$ for
$V$. For $U$ we may use any of the averages allowed in
\eqref{pair-average} for which $T_U$ varies by at most a constant on spatial
balls of radius $1/\ell$ at each time. Then
\begin{equation}\label{mixed-averages}
 \int\frac{T_U^{a-1}|V|^2}{W^{a-q}}
 \lesssim\kappa_0^{-(a-1)(q-1)}K^{1-2(a-1)(q-1)/a}.
\end{equation}
Indeed, take a terminal center in each group as center of its
enclosing ball. For groups from opposite families the distance
$D$ between the centers is at least $\kappa_0s$, so
$\ell^2/(Ds_*)\leq1/\kappa_0$. By Lemma~\ref{lem:sep}, after
normalization to mass one, we may take $D_0\lesssim\kappa_0^{-a/2}$
in \eqref{pair-average}. It follows that
\[
 \int\frac{(T_U T_V)^{a/2}}{W^{a-q}}
 \lesssim\kappa_0^{-a(q-1)/2}K^{2-q}.
\]
We have $\int T_V^a/W^{a-q}\lesssim K$ by \eqref{persp}. Interpolate with
weight $2(a-1)/a$ on the last displayed estimate to obtain
\[
 \int\frac{T_U^{a-1}T_V}{W^{a-q}}
 \lesssim\kappa_0^{-(a-1)(q-1)}K^{1-2(a-1)(q-1)/a}.
\]
Local orthogonality on spatial balls of radius $1/\ell$ proves
\eqref{mixed-averages}, since $W$ and $T_U$ are comparable to
their central values there. Only spatial translations enter this
last step, so no bound on the diameter of $V$ is needed.

\subsubsection{Caps near a proper spatial plane}
When $d_0<d$ we can obtain the higher moment directly on a slice
at width $\ell$. This completes all but the last step of the
induction on $d_0$.
\begin{lem}\label{proper}
Assume Proposition~\ref{uniform} in all dimensions below $d$. In
dimension $d$ the same estimate holds if the centers of the caps of
width $s_*$ are within $B_0s_*$ of an affine $d_0$-plane, $0\leq d_0<d$.
The bound is uniform in the plane.
\end{lem}

\begin{proof}
Induct on $d_0$, starting with $d_0=0$ as in Subsection~\ref{sec:base}.
Suppose $1\leq d_0<d$ and the assertion fails. Apply the preceding
reduction at this $d_0$. Lemma~\ref{lem:sep} is available by the
induction hypothesis at $d_0-1$. It remains to raise the exponent
on the family $U$.

Choose the projection of one of its centers onto $L$ as the origin.
Rotate the spatial coordinates so that $L=\R^{d_0}\times\{0\}$,
subtract the tangent plane at the origin, and write
$\xi=(\xi',\xi'')$. Transform both families and all weights,
transporting the averages for $V$. The rotation need not preserve
the grid. We apply $K$ and Lemma~\ref{lem:sep} to the corresponding
subfamilies in the original coordinates. On the support of
$\widehat U$ we have
\[
 |\xi'|\lesssim s,\qquad |\xi''|\lesssim s_*,\qquad
 |\tau-\phi(\xi',0)|\lesssim s_*^2+s s_*\lesssim\ell^2.
\]
For the last inequality use $\nabla\phi(0)=0$ and the upper Hessian
bound. This is the reason for using width $\ell$ before restricting
the phase to $L$.

Group the centers in $U$ according to the cubes $H$ of side $\ell$
containing their projections onto $L$. For a cube with center $w$
use the velocity $v_H=(\nabla_{\xi'}\phi(w,0),0)$ and take
$T_H=P_H|F_H|^2$ with the full $(d+1)$-dimensional kernel of
Subsection~\ref{sec:prelim} at width $\ell$ and velocity $v_H$. The
preceding support bounds and Taylor's formula give
\[
 |\xi-(w,0)|\lesssim\ell,\qquad
 |\tau-\phi(w,0)-v_H\cdot(\xi-(w,0))|\lesssim\ell^2 .
\]
Consequently $|F_H|^2\lesssim T_H$. For each terminal center
$c_i$ in the group we have $|\nabla\phi(c_i)-v_H|\lesssim s$.
In particular,
\[
 s_*|y+u\nabla\phi(c_i)|+s_*^2|u|
 \lesssim\ell |y+u v_H|+\ell^2|u|.
\]
Thus $W_H$ obeys the slow variation condition for this kernel,
and $P_H W_H\lesssim W_H$. The hypotheses on $T_U=\sum_H T_H$
in \eqref{mixed-averages} are fulfilled.

For fixed $x''$ apply Proposition~\ref{uniform} in dimension $d_0$ at
$(A,q)$ to the groups $F_H$ with phase $\xi'\mapsto\phi(\xi',0)$
and weights
\[
 (T_H^{A-a} W_H^{a-q})^{1/(A-q)} .
\]
Indeed the Fourier support projects into the required caps,
the restricted phase satisfies \eqref{hessian}, and the last
$d-d_0$ components of $v_H$ vanish. In particular the weights obey
\eqref{tube} on each slice. The argument of \eqref{extra} uses
only the pointwise bound $|F_H|^2\lesssim T_H$ and slow variation.
Taking the $q$th root and applying Minkowski in $L^q(\mathrm{d}x'')$ therefore
gives, with $W\geq\sum_H W_H$,
\[
 \int\frac{|U|^{2A}}{T_U^{A-a} W^{a-q}}
 \lesssim
 \left(\sum_H\left(\int\frac{|F_H|^{2a}}{W_H^{a-q}}\right)^{1/q}\right)^q
 \leq K.
\]
Use this bound in \eqref{xyz} together with
$\int |V|^{2a}/W^{a-q}\leq K$ and \eqref{mixed-averages}. The resulting
bound is $O_{\kappa_0}(K^{1-2\vartheta(a-1)(q-1)/a})=o(K)$,
which proves \eqref{mixed} and gives the contradiction.
\end{proof}

From now on we take $d_0=d$. Lemma~\ref{proper} supplies the
$(d-1)$-plane estimate needed in Lemma~\ref{lem:sep} for this last
step. The rest of the argument concerns coverings in velocity space.

\section{Decoupling near hyperplanes}\label{sec:hyperplanes}
We now prove Proposition~\ref{sparse}, assuming Proposition~\ref{uniform}
in all lower dimensions. We treat equal widths first, with $q=a$ in
Subsection~\ref{sec:early} and general $q$ in Subsection~\ref{sec:late}.
The main argument compares the number of covering hyperplanes at
successive scales. Subsection~\ref{sec:widths} then removes the
restriction on the widths by means of a local square estimate and a
splitting at a median width.

\subsection{Hyperplane covers at successive scales}\label{sec:records}

A hyperplane $\Pi$ \emph{covers} a dyadic cube $Q$ of side $r$ if
$\dist(\nabla\phi(c_Q),\Pi)\leq C_1r$, where $c_Q$ is the center of $Q$.
Increasing the fixed parameters at the outset, we may suppose that
$C_0\geq1+\sqrt d$ and $C_1\geq1+\Lambda\sqrt d$.

\subsubsection{Choice of an extremizing sequence}
Let $K(M)$ be the least constant in \eqref{ineq} for equal widths
and at most $M$ covering hyperplanes. The depth, the phase satisfying
\eqref{hessian} and the number of caps are arbitrary. Grouping the
caps by hyperplane and applying Subsubsection~\ref{sec:velocity} gives
\[
 \left(\int\frac{|F|^{2a}}{W^{a-q}}\right)^{1/(2a)}
 \lesssim\sum_{\Pi}m_\Pi^{q/(2a)}
 \leq M^{1-q/(2a)}\left(\sum_i\mu_i\right)^{q/(2a)}.
\]
Thus $K(M)\lesssim M^{2a-q}$. Suppose the conclusion fails, so that
\[
 \alpha=\limsup_{M\to\infty}\frac{\log K(M)}{\log M}>0 .
\]
Choose $N\to\infty$ realizing this upper limit and, for each $N$,
maximize $K(M)/M^{\alpha/2}$ over $1\leq M\leq N$. Then $M\to\infty$ and
\begin{equation}\label{record}
 \begin{aligned}
 K(M)&=M^{\alpha+o(1)},\\
 K(m)&\leq(m/M)^{\alpha/2}K(M) &&(1\leq m\leq M),\\
 K(m)&\leq m^\alpha M^{o(1)} &&(1\leq m\leq CM).
 \end{aligned}
\end{equation}
Indeed, $N^{\alpha/2-o(1)}\leq K(M)M^{-\alpha/2}
\leq M^{\alpha/2+o(1)}$, whence $\log M/\log N\to1$. The last
estimate is uniform in $m$, since for each $\delta>0$ we have
$K(m)\lesssim_\delta m^{\alpha+\delta}$ for all $m$.

Take an example of mass one with integral at least $(1-M^{-100})K(M)$.
If a subfamily $E$ can be covered by $m$ hyperplanes in the sense of
Proposition~\ref{sparse}, the triangle inequality and the estimate for
the complement give
\begin{equation}\label{extreme}
 \begin{aligned}
 1-(1-\mu(E))^{q/(2a)}-O(M^{-100})
 &\leq\left(\frac{\int |F_E|^{2a}/W^{a-q}}{K(M)}\right)^{1/(2a)}\\
 &\leq\left(\frac{K(m)\mu(E)^q}{K(M)}\right)^{1/(2a)}.
 \end{aligned}
\end{equation}
In particular, a subfamily of mass bounded below cannot be covered by
$o(M)$ hyperplanes.

Choose the dyadic ancestors so that all terminal cubes have a common
ancestor. Rescale this ancestor to a unit cube, keeping the total mass
one, and write $s_*=2^{-k}$ for the terminal width.
Assign one covering hyperplane to each terminal cube and call its
index the label of the cube. For an occupied cube $v$, let $M(v)$
count the distinct labels below it. These counts always refer to the
original tree, even after restricting the terminal set.

Sample a terminal cube according to its mass and write $v_j$ for its
ancestor at depth $j$. Then
\[
 S(j)=1-\log_M M(v_j)
\]
is nondecreasing and $S(k)=1$. An increase of $h$ in $S$ means that
the number of distinct labels has fallen by a factor of $M^h$.
We turn this ratio into a covering bound for the smaller cubes.

\begin{lem}\label{lem:cover}
Let $u$ be an occupied cube and $1\leq m\leq M(u)$. All descendants
$v$ with $M(v)\geq m$ can be covered, at their respective widths, by
\[
 O_d\left(\frac{M(u)}m\log\frac{2M(u)}m\right)
\]
of the hyperplanes assigned below $u$.
\end{lem}

\begin{proof}
For each $v$ take the set of labels below $u$ whose hyperplanes
cover $v$. This set contains all labels below $v$, since for any
terminal center $c$ in $v$ of side $s_v$,
\[
 |\nabla\phi(c)-\nabla\phi(c_v)|
 \leq\Lambda\sqrt d\,(s_v-s_*)/2 .
\]
The covering condition is a pair of linear inequalities in the unit
normal and offset of the hyperplane. These sets have bounded VC
dimension. Apply the $\varepsilon$-net theorem of Haussler and
Welzl~\cite[Theorem~3.8]{HW} with $\varepsilon=m/(2M(u))$ to the
uniform measure on the labels below $u$.
\end{proof}

\subsubsection{Concentration at the initial depth}
We first rule out a division of the mass between cubes retaining
$M^{1-o(1)}$ labels and cubes retaining at most $M^{1-\eta_0}$
labels for a fixed $\eta_0>0$.
\begin{lem}\label{lem:atom}
For any choice of depths $j=j(M)$, a weak limit of the laws of $S(j)$
which gives positive mass to zero is the point mass at zero.
\end{lem}

\begin{proof}
Fix $0<\eta<\eta_0$. Let $U,V$ be the sums over the events
$S(j)\leq\eta$ and $S(j)\geq\eta_0$, respectively. By Lemma~\ref{lem:cover},
$O(M^\eta\log(2M))$ hyperplanes cover the cubes of $U$.
Assign each such cube to one covering hyperplane and let $U_\Pi$
be the sum for $\Pi$. Form $T_{U_\Pi}$ at depth $j$. The
single-hyperplane case of \eqref{extra} and the original bound
inside each ancestor give
\[
 \int\frac{|U_\Pi|^{2A}}{T_{U_\Pi}^{A-a}W^{a-q}}\lesssim K(M),\qquad
 \int\frac{T_{U_\Pi}^a}{W^{a-q}}\lesssim K(M).
\]
Here $W$ is the original total weight. Each ancestor $v$ contributing to
$V$ has at most $M^{1-\eta_0}$ distinct labels. By \eqref{record} the integral
constant in each such cube is at most $M^{-\alpha \eta_0/2}K(M)$.
Apply \eqref{local-orth} at fixed time with weight
$T_{U_\Pi}^{a-1}/W^{a-q}$, then \eqref{persp} and H\"older's inequality.
We get
\[
 \int\frac{|V|^2T_{U_\Pi}^{a-1}}{W^{a-q}}
 \lesssim\int\frac{(\sum_v|V_v|^2)T_{U_\Pi}^{a-1}}{W^{a-q}}
 \lesssim M^{-\alpha \eta_0/(2a)}K(M).
\]
For the first inequality both $T_{U_\Pi}$ and $W$ are slowly varying on
spatial balls of radius $2^j$. The second uses the preceding bound inside
each $v$ with its mass in \eqref{persp}. By \eqref{xyz},
\[
 \int\frac{|U_\Pi V|^a}{W^{a-q}}
 \lesssim M^{-\alpha\eta_0\vartheta/(2a)}K(M).
\]
Choose $a\eta<\alpha\eta_0\vartheta/(2a)$. Summing over $\Pi$ in
$L^a(W^{q-a})$ now gives $\int |UV|^a/W^{a-q}=o(K(M))$.

Let $\rho$ be the mass of the limiting atom. Choose $\eta_0,\eta$
as above at continuity points of the limiting distribution. Apply
\eqref{sum} to $U+V$ and the triangle inequality to the omitted terms,
using \eqref{extreme} for their norm. First let $M\to\infty$ along
the subsequence, then let $\eta_0\to0$. The omitted mass tends to
zero and we obtain
\[
 1\leq\big(\rho^q+(1-\rho)^q\big)^{1/(2a)} .
\]
Since $q>1$ and $\rho>0$, we have $\rho=1$.
\end{proof}

Let $j_0$ be the first depth at which every ball of radius
$\sqrt d\,2^{-j_0}$ contains terminal centers of total mass at most
$1/2$. By \eqref{extreme} the largest terminal mass tends to zero.
For each fixed $C$, a ball of radius $Cs_*$ contains $O_{d,C}(1)$
terminal centers. Thus $j_0$ exists and $k-j_0\to\infty$.

At depth $j_0-1$ some ball contains mass greater than $1/2$. For
fixed $C'\geq0$ it meets $O_{d,C'}(1)$ cubes at depth $j_0+C'$.
Those with $M(v)\leq M^{1-\eta_0}$ have total mass $o(1)$ for every
fixed $\eta_0>0$, by \eqref{extreme}. Every weak limit of the laws
of $S(j_0+C')$ thus gives mass at least $1/2$ to zero.
Lemma~\ref{lem:atom} gives
\begin{equation}\label{jstart}
 S(j_0+C')\longrightarrow0\quad\text{in probability for each fixed integer }C'\geq0.
\end{equation}

\subsection{The unweighted estimate before the median scale}\label{sec:early}

Take $q=a$. Let $R$ be the least nonnegative integer for which
$\Pr\{S(j_0+R)\geq1/2\}\geq1/2$. By \eqref{jstart}, $R\to\infty$.
Measure depth from $j_0$ in units of $R$ by writing
$S_R(x)=S(j_0+\lfloor xR\rfloor)$ for $0\leq x\leq1$.

At widths $s=2^{-j_0}$, $\ell=s2^{-\lfloor4R/5\rfloor}$ and
$h=s2^{-R}$, the ratio in Lemma~\ref{lem:finer} for cubes separated
by a fixed multiple of $s$ satisfies
\[
 \frac{\ell^2}{sh}\sim 2^{-3R/5}\longrightarrow0.
\]
We use $4/5$ only because it lies strictly between $1/2$ and $1$.
We record the increments of $S_R$ up to $9/10$ to leave room on
the right of $4/5$.

\begin{lem}\label{lem:delay}
Along the sequence of near extremizers in Subsection~\ref{sec:records}
with $q=a$, we have
\begin{equation}\label{delay}
 S_R(4/5)\longrightarrow0\quad\text{in probability}.
\end{equation}
\end{lem}

We will use \eqref{delay} in Subsection~\ref{sec:late}. The rest of
this subsection is devoted to its proof.

\subsubsection{Selection of a family of paths}
Suppose \eqref{delay} fails. After passage to a subsequence, the law
of $S_R(4/5)$ has a weak limit other than the point mass at zero.
By Lemma~\ref{lem:atom} this limit has no atom at zero. Hence for
some $a_0>0$ and all large $M$, $\Pr\{S_R(4/5)\geq a_0\}>7/8$.
By minimality of $R$, $\Pr\{S_R(9/10)\leq1/2\}\geq1/2$.
In view of \eqref{jstart}, we may therefore retain a set of paths
of probability at least $1/4$ on which, uniformly,
\[
 S_R(0)=o(1),\qquad S_R(4/5)\geq a_0,\qquad S_R(9/10)\leq1/2.
\]

We select a single family of paths on which to compare the numbers
of labels at several depths. Put $n=\lfloor\sqrt{\log M}\rfloor$ and
classify the paths just retained according to the integers
\[
 b_i=\left\lfloor nS_R\left(\frac{i}{10n}\right)\right\rfloor,
 \qquad 0\leq i\leq9n.
\]
There are at most $(n+1)^{9n+1}=M^{o(1)}$ classes. Let $E$ be one
of largest mass. Thus $\mu(E)\geq M^{-o(1)}$. Since the $b_i$ are
nondecreasing, the measure
\[
 \nu_M=\frac1n\sum_{i=1}^{9n}(b_i-b_{i-1})\delta_{i/(10n)}
\]
is positive, has mass at most $1/2$ and satisfies
$\nu_M([0,4/5])=(b_{8n}-b_0)/n\geq a_0-o(1)$.
Passing to a subsequence we may assume that $\nu_M$ converges weakly
to a measure $\nu$ on $[0,9/10]$. In particular
$\nu([0,4/5])\geq a_0$ by the Portmanteau theorem~\cite{Bill}.

For each fixed $0<x<9/10$ with $\nu(\{x\})=0$ we have, uniformly
on $E$ and for integers $j$ in any fixed bounded set,
\[
 S(j_0+\lfloor xR\rfloor+j)=\nu([0,x])+o(1).
\]
Indeed, for $y=x+j/R$ and $i=\lfloor10ny\rfloor$,
\[
 \frac{b_i}{n}\leq S_R(y)<\frac{b_{i+1}+1}{n}.
\]
Both bounds tend to $\nu([0,x])$, since $b_0/n=o(1)$ and the two
mesh points tend to the continuity point $x$. At $x=0$ we use only $S(j_0)=o(1)$ on
$E$. This convention allows $\nu$ to have an atom at the origin.

Fix such a continuity point $x$ and put $v=\nu([0,x])$, or take
$x=0$ and $v=0$. Measure all subsequent depths from this
start. Lemma~\ref{lem:cover} covers the retained cubes $w$ at the
starting depth by $M^{v+o(1)}$ hyperplanes. With the phase fixed,
let $K_w$ denote the best unweighted integral constant on the
retained terminal positions below $w$. Then for some $w$,
\begin{equation}\label{template}
 K_*=K_w=M^{\alpha(1-v)+o(1)}.
\end{equation}
Indeed, by \eqref{extreme} the integral over the retained sum is at
least $K(M)(\mu(E)/2-O(M^{-100}))^{2a}$. Consequently
\[
 M^{\alpha-o(1)}\leq\int |F_E|^{2a}
 \leq M^{\alpha v+o(1)}\left(\sum_w K_w^{1/a}m_w\right)^a
 \leq M^{\alpha v+o(1)}\max_w K_w .
\]
Here the middle inequality is \eqref{record} applied at the starting
depth, and $m_w$ counts the retained mass. Conversely, $w$ has
$M^{1-v+o(1)}$ labels, so \eqref{record} gives the upper bound for $K_w$.

Rescale this cube to unit size and subtract the tangent plane at
its center. Thus $\phi(0)=0$, $\nabla\phi(0)=0$ and $|\nabla\phi|\lesssim1$
on a fixed enlargement. The velocities undergo a translation and
dilation. Fix any finite list of subsequent continuity points.
If $S$ increases by $h+o(1)$ between two selected depths, one of which
may be the starting depth, Lemma~\ref{lem:cover} gives a cover of the later cubes
inside each earlier cube by $M^{h+o(1)}$ hyperplanes. This cover depends only on the retained
positions and the original labels. We may thus choose new waves
on these positions with $\sum_i\|f_i\|_{2a}^2=1$ and integral at
least $(1-M^{-100})K_*$. All masses below refer to these new waves.
The label counts $M(Q)$ are still those of the original tree.

There are two cases. A gap in $\supp\nu$ makes the cost of passing
from width $\sqrt{s}$ to width $s$ at most $M^{o(1)}$ for a suitable
$s$. If $\supp\nu$ contains an interval, we compare transverse
selection near its left endpoint with decoupling at a later depth.

\subsubsection{A gap in the support}

Suppose that $\supp\nu$ contains no nondegenerate interval. Choose an open
interval in $(4/5,9/10)$ disjoint from the support and extend it to the left
until it reaches a point $z$ of the support. Such a point exists since
$\nu([0,4/5])>0$. If $z>0$, take a continuity point $x<z$ so close
to $z$ that, with $r=3(z-x)$, the interval $[x+r/2,x+r]$ lies in
the gap. Then $h=\nu((x,x+r/2])>0$. If $z=0$, take $x=0$ and $r>0$
small enough that $[r/2,r]$ lies in the gap. In this case put
$h=\nu([0,r/2])$ to include the mass at the origin.

Restart the depth count at $x$ and put $s=2^{-\lfloor rR\rfloor}$.
The cubes of width $s$ are covered by $M^{h+o(1)}$ hyperplanes. Within each
cube of width $C\sqrt s$ only $M^{o(1)}$ hyperplanes are needed, since the
limiting increment across the second half of the depth range vanishes.
Throughout, we round widths to nearby dyadic scales. A uniform upper bound
for the constants of the subtrees rooted at the $s$-cubes is
$\overline K_s=M^{\alpha(1-v-h)+o(1)}$.

Let $\Omega$ be the largest total mass of $s$-cubes $u$ for which
$\nabla\phi(c_u)$ lies within $C's$ of a common affine hyperplane,
where $C'$ is a sufficiently large fixed constant. Denote a maximizing
family by $\mathcal U$ and the sum below $u$ by $F_u$. By the
single-hyperplane estimate of Subsubsection~\ref{sec:velocity},
\[
 \|F_{\mathcal U}\|_{2a}^2\lesssim
 \sum_{u\in\mathcal U}\|F_u\|_{2a}^2\leq\overline K_s^{1/a}\Omega .
\]
On the complement the same squared norm is at most $K_*^{1/a}(1-\Omega)$.
The triangle inequality, our choice of waves and \eqref{template} give
\[
 1-\sqrt{1-\Omega}\leq M^{-\alpha h/(2a)+o(1)}\sqrt\Omega+O(M^{-100}).
\]
Since $1-\sqrt{1-\Omega}\geq\Omega/2$, Young's inequality gives
$\Omega\lesssim M^{-\alpha h/a+o(1)}+M^{-100}$.

Form $T$ at width $s$. We claim that, with $c=(a-1)/(a(3-a))$,
\begin{equation}\label{cone}
 \|T\|_a\lesssim 1+\Omega^c \overline K_s^{1/a}.
\end{equation}
Write $s_*$ for the rescaled terminal width. A smooth spatial
low-pass cutoff at frequency $s_*$ applied to $T$ gives an $L^a$
norm of $O(1)$. Indeed, commute the cutoff with $P_u$. For each
terminal cap only boundedly many neighboring caps contribute to
the resulting products. By H\"older and the $L^a$ contraction of
$P_u$, the sum over $u$ is bounded in $L^a$ by a constant times
$\sum_i\|f_i\|_{2a}^2=1$.

By \eqref{gradient-diff}, every frequency $(\xi,\tau)$ of
$P_u|F_u|^2$ satisfies
\[
 |\tau-\nabla\phi(c_u)\cdot\xi|\lesssim s|\xi|+s_*^2 .
\]
On the complementary support $|\xi|\gtrsim s_*$ the right-hand
side is $O(s|\xi|)$. Use a smooth multiplier
equal to one on this cone, times the spatial high-pass cutoff. At
each such frequency all contributing velocities lie within $C's$ of
the hyperplane $\{v:v\cdot \xi=\tau\}$. Their total mass is at most
$\Omega$. Apply Lemma~\ref{lem:overlap} at the lower exponent
$(1+a)/2$ with $\pi_u=m_u$ and $g_u=P_u|F_u|^2/m_u$ for $m_u>0$. Since
$\sum_u m_u\|g_u\|_a^a\leq\sum_u m_u^{1-a}\|F_u\|_{2a}^{2a}\leq \overline K_s$,
this proves \eqref{cone}.

Cover physical space by balls $B$ of radius $1/s$ centered on a
lattice with bounded overlap. Take Schwartz windows $\chi_B$ with
$|\chi_B|\geq1$ on $B$ and Fourier support in a ball of radius $O(s)$
about zero. Choose a dyadic width $C\sqrt{s}\leq r_1<2C\sqrt{s}$.
For an ancestor $Q$ of width $r_1$, the support of
$\widehat{\chi_B F_Q}$ satisfies
\[
 |\xi-c_Q|\leq\sqrt d\,r_1/2+C_0s_*+O(s),\qquad
 |\tau-\phi(\xi)|\leq C_0s_*^2+O_{d,\Lambda,C_0}(s).
\]
Since $s_*\leq s$, choosing $C$ large gives \eqref{spec} with the
original $C_0$. The cover at width $s$ also covers these ancestors,
by the gradient bound in Lemma~\ref{lem:cover}. Thus \eqref{record}
costs at most $M^{\alpha h+o(1)}$ in decoupling down to width $r_1$.

In each $Q$ group the $s$-cubes by their $M^{o(1)}$ covering
hyperplanes. For each group $j$ form $T_j$ at width $s$ and put
$I_j=|F_j|^{2A}/T_j^{A-a}$, $\beta=(a-1)/(A-1)$, with $A$ as in
\eqref{raised-exponent}.
Since $\beta(A-a)=(a-1)(1-\beta)$, H\"older's inequality gives,
for any sufficiently large $N$,
\begin{align*}
 |B|^{-1}\|\chi_B F_j\|_{2a}^{2a}
 &\lesssim_N (w_{1/s}*I_j)(z_B)^\beta
 \left(\frac1{|B|}\int\frac{|F_j(z)|^2T_j(z)^{a-1}}
 {(1+s|z-z_B|)^N}\,\mathrm{d}z\right)^{1-\beta}\\
 &\lesssim (w_{1/s}*I_j)(z_B)^\beta T_j(z_B)^{a(1-\beta)} .
\end{align*}
The first bound uses the rapid decay of $\chi_B$. For the second,
apply local quadratic orthogonality on spatial balls of radius $1/s$
at each time. Since the velocities are bounded, \eqref{tube} gives
$T_j(z)\lesssim(1+s|z-z_B|)^L T_j(z_B)$.

Pass from each $Q$ to its groups by Cauchy--Schwarz at cost
$M^{o(1)}$. Take the $1/a$ power of the last bound and sum over
all groups, using H\"older with powers $\beta/a,1-\beta,\beta(a-1)/a$
and $\sum_jm_j=1$. Since $\sum_jT_j=T$, this gives
\[
 \av_B |F|^{2a}\lesssim M^{\alpha h+o(1)}
 \left(\sum_j m_j^{1-a}(w_{1/s}*I_j)(z_B)\right)^\beta
 T(z_B)^{a(1-\beta)} .
\]
By the single-hyperplane case of \eqref{extra},
$\sum_jm_j^{1-a}\int I_j\lesssim\overline K_s$. Multiply by $|B|$,
sum over $B$ and apply H\"older and \eqref{cone}. We obtain
\[
 K_*\lesssim M^{\alpha h+o(1)}\overline K_s^\beta
       (1+\Omega^{ac}\overline K_s)^{1-\beta}.
\]
Dividing by $K_*$ and using \eqref{template}, we get
\[
 1\lesssim M^{o(1)}
 \left(M^{-\alpha(1-v-h)+o(1)}+\Omega^{ac}\right)^{1-\beta}.
\]
Since $\alpha\leq a$ and $1-v-h\geq1/2\geq h$, the last expression
is at most $M^{-\alpha hc(1-\beta)+o(1)}$. This is impossible as
$h>0$ and $\beta<1$.

\subsubsection{A decoupling inequality at two depths}
Now suppose that $\supp\nu$ contains an interval. Fix the normalized
phase and a nonempty set of terminal positions of width $s_*$ in
$[-1/2,1/2]^d$, with $\nabla\phi(0)=0$. The terminal cubes belong
to the dyadic subdivision of this cube at a common depth.
As in \eqref{template}, $K_*$ denotes the optimal integral constant
for these positions at $q=a$, and $K_\omega$ the constant for the
descendants of $\omega$.
Thus $K_\omega\leq K_*$. All maxima below are over occupied cubes.

As in the multilinear reduction of Bourgain and Guth~\cite{BG}
and \cite[Propositions~5.5 and~5.6]{BD15}, we separate the contribution
near a hyperplane on each ball. Here the price of choosing one
transverse tuple must depend only on the number of covering
hyperplanes at an intermediate depth. In particular, the exponent
in this price must be independent of the number of iterations.

\begin{prop}\label{prop:two-depths}
Let $j_*$ be a sufficiently large integer and set
\[
 D=d j_*+C_{d,\Lambda},\quad k_0=4D,\quad k_{i+1}=2k_i-D,\quad
 \beta_*=\min\left\{1,\frac{1}{d(a-1)}\right\}.
\]
Here $C_{d,\Lambda}$ is a sufficiently large integer. Suppose the
occupied cubes at depth $k_0$ are covered at their own width by
$H$ hyperplanes. For each $J\geq1$ such that $k_J$ does
not exceed the terminal depth,
\begin{equation}\label{two-depths}
 1\leq C\max_{Q\text{ at depth }\lfloor j_*/2\rfloor}\frac{K_Q}{K_*}
   +C_J H^{C'}
    \left(\max_{\omega\text{ at depth }k_J}
                   \frac{K_\omega}{K_*}\right)^{\beta_*^J}.
\end{equation}
The exponent $C'$ is independent of $H$, $J$ and $j_*$.
\end{prop}

In the first term the hyperplane may vary from ball to ball.
The second term uses one transverse tuple throughout. Each step
doubles the distance of the depth from $D$ and multiplies the
exponent of the linear constant by $\beta_*$. The inequality
$2\beta_*>1$ is where we use strict subcriticality.

\begin{proof}[Deduction of Lemma~\ref{lem:delay}]
Fix $[x_*,x_*+2c]$ in the interior of $\supp\nu$, with $c>0$.
Since $2\beta_*>1$, we may fix $J$ so large that
\[
 \alpha(2\beta_*)^J\nu((x_*+c/2,x_*+c))>6C' .
\]
Recall that $k_J=(3\cdot2^J+1)D$. Accordingly we take
\[
 r=\frac{c}{(3\cdot2^J+1)d},\qquad j_*=\lfloor rR\rfloor .
\]
Write $\nu_x(t)=\nu((x,x+t])$. By Fubini,
\[
 \frac2c\int_{x_*}^{x_*+c/2}\nu_y(4dr)\,\mathrm{d}y
 \leq\frac{8dr}{c}\nu([0,9/10])\leq\frac4{3\cdot2^J+1}.
\]
Thus a set of $x$ of positive measure in $[x_*,x_*+c/2]$ satisfies
$\nu_x(4dr)\leq3\cdot2^{-J}$. Choose one for which
$x,x+r/2,x+4dr,x+c$ are continuity points. In particular,
$\nu_x(c)\geq\nu((x_*+c/2,x_*+c))$ and $\nu_x(r/2)>0$.

Apply \eqref{template} at this $x$. The depths $\lfloor j_*/2\rfloor$,
$k_0$ and $k_J$ differ from $rR/2$, $4drR$ and $cR$ by
$O_{d,\Lambda,J}(1)$. Hence \eqref{record} and Lemma~\ref{lem:cover} give
\[
 \begin{gathered}
 \max_Q\frac{K_Q}{K_*}\leq M^{-\alpha\nu_x(r/2)+o(1)},\qquad
 H\leq M^{\nu_x(4d r)+o(1)},\\
 \max_\omega\frac{K_\omega}{K_*}\leq M^{-\alpha\nu_x(c)+o(1)} .
 \end{gathered}
\]
Inserting these bounds into \eqref{two-depths}, we obtain
\[
 1\leq C M^{-\alpha\nu_x(r/2)+o(1)}
  +C_J M^{3C'2^{-J}-\alpha\beta_*^J\nu_x(c)+o(1)}.
\]
By our choice of $J$ the second exponent is at most
$-3C'2^{-J}+o(1)$. Keeping $J$ fixed and letting $M$ tend to
infinity gives the desired contradiction.
\end{proof}

\subsubsection{Reduction to a multilinear estimate}
We turn to Proposition~\ref{prop:two-depths}. Let $s=2^{-j_*}$ and
take terminal waves of total mass one. Cover physical space by balls
$B$ of radius $1/s$ centered on a lattice with bounded overlap. Put
$\mathcal E(B)=\int_B|F|^{2a}$. We sum these integrals with multiplicity
when computing the $\mathcal E$-mass of a collection of balls.

Localization to $B$ increases the normal thickness by $O(s)$.
We therefore take whole ancestor cubes $Q$ of width
$r=2^{-\lfloor j_*/2\rfloor}$, so $s\leq r^2\leq 2s$. For a
hyperplane $\Pi$ in velocity space write
\[
 F_\Pi=\sum_{Q:\,\dist(\nabla\phi(c_Q),\Pi)\leq C_1r} F_Q .
\]
Removing these cubes leaves a sum of complete subtrees. This
avoids taking a Fourier projection onto the inverse image of a
strip under the gradient map.

\begin{prop}[The contribution near a hyperplane]\label{prop:narrow}
With the above notation,
\begin{equation}\label{narrow}
 \sum_B\sup_\Pi\int_B|F_\Pi|^{2a}
 \lesssim \left(\sum_Q\|F_Q\|_{2a}^2\right)^a .
\end{equation}
The hyperplane may be chosen independently on each ball.
\end{prop}

\begin{proof}
Choose Schwartz functions $\chi_B$ by translation and dilation
of a fixed window such that $|\chi_B|\geq1$ on $B$ and each
Fourier support lies in a ball of radius $O(s)$ about the origin.
Since $|\nabla\phi|$ is bounded on the enlarged unit cube, the
functions $\chi_B F_Q$ satisfy \eqref{spec} at width $r$ with a
fixed enlargement. Apply the single-hyperplane estimate to the
selected cubes and enlarge the sum on the right to include all $Q$.
This gives
\[
 \sup_\Pi\left(\int_B|F_\Pi|^{2a}\right)^{1/a}
 \lesssim\sum_Q\|\chi_B F_Q\|_{2a}^2 .
\]
Take the $\ell^a$ norm over $B$. Minkowski's inequality and
$\sum_B|\chi_B|^{2a}\lesssim1$ give the assertion.
\end{proof}

Call $B$ narrow if the supremum in \eqref{narrow} exceeds
$2^{-2a}\mathcal E(B)$ and broad otherwise. On a broad ball,
$\|F-F_\Pi\|_{L^{2a}(B)}\geq\frac12\|F\|_{L^{2a}(B)}$ for every $\Pi$.
To iterate the multilinear inequality we need the same transverse
caps on a large family of broad balls.

\begin{prop}[Selection of transverse caps]\label{prop:transverse}
Suppose the broad balls have total $\mathcal E$-mass at least $K_*/4$
and the caps at depth $k_0$ are covered at their own width by $H$
hyperplanes. There are $d+1$ such caps $\theta_1,\ldots,\theta_{d+1}$
and translations $z_1,\ldots,z_{d+1}$ for which
\begin{equation}\label{tuple}
 \int\prod_{i=1}^{d+1}
 \left|\frac{F_{\theta_i}(z+z_i)}{\sqrt{m_{\theta_i}}}\right|^{2a/(d+1)}\,\mathrm{d}z
 \gtrsim H^{-C} K_* .
\end{equation}
Each velocity $\nabla\phi(c_{\theta_i})$ after the first is at distance
at least $s$ from the affine span of the preceding velocities.
The exponent $C$ is independent of $s,H$ and the terminal depth.
\end{prop}

\begin{proof}
Omit zero-mass caps and form the tube averages $T_\theta$ at depth
$k_0$. Since $K_*$ applies to every subfamily, Jensen's inequality gives
\[
 \int T^a\leq\sum_\theta m_\theta^{1-a}\int T_\theta^a
 \leq K_*\sum_\theta m_\theta=K_* .
\]
For a subfamily $I$ of the fine caps write $T_I=\sum_{\theta\in I}T_\theta$.
For any measurable set $E$ we claim
\begin{equation}\label{bad}
 \int_E |F_I|^{2a}\lesssim H^{2a-1}K_*^{a/A}
 \left(\int_E T_I^a\right)^{1-a/A}.
\end{equation}
Group the caps in $I$ by covering hyperplane. By \eqref{extra},
\[
 \sum_j\int\frac{|F_j|^{2A}}{T_j^{A-a}}
 \lesssim K_*\sum_j m_j^a\leq K_* ,
\]
where $j$ indexes the groups. Use
\[
 |F_j|^{2a}=
 \left(\frac{|F_j|^{2A}}{T_j^{A-a}}\right)^{a/A}(T_j^a)^{1-a/A}
\]
and apply H\"older in $j$ and on $E$. The inequalities
$\sum_jT_j^a\leq T_I^a$ and
$|F_I|^{2a}\leq H^{2a-1}\sum_j|F_j|^{2a}$ give \eqref{bad}.

Among the broad balls discard those at whose centers
\[
 \sum_\theta m_\theta^{1-a}T_\theta^a>L_0 T^a.
\]
By slow variation and the first display of the proof, the integral
of $T^a$ on their union is at most $CK_*/L_0$. Bounded overlap and
\eqref{bad} bound their $\mathcal E$-mass by $CH^{2a-1}L_0^{-(1-a/A)}K_*$.
Taking $L_0$ to be a sufficiently large fixed power of $2H$ leaves
at least $K_*/8$.

Fix a hyperplane $\Pi$ and let $I_\Pi$ consist of all fine caps
below the cubes $Q$ omitted from $F_\Pi$. Since
$C_1\geq1+\Lambda\sqrt d$, each $\theta\in I_\Pi$ satisfies
\[
 \dist(\nabla\phi(c_\theta),\Pi)
 \geq (C_1-\Lambda\sqrt d/2)r\geq s.
\]
The exact identity $F-F_\Pi=F_{I_\Pi}$ gives on each remaining ball
\[
 \mathcal E(B)\leq 2^{2a}\int_B|F_{I_\Pi}|^{2a}.
\]
Consider the balls on which $T_{I_\Pi}\leq\sigma T$ at the center.
On their union $E$ we have $T_{I_\Pi}\lesssim\sigma T$ by slow
variation. Thus $\int_E T_{I_\Pi}^a\lesssim\sigma^a K_*$.
By bounded overlap and \eqref{bad}, their total $\mathcal E$-mass
is at most
\begin{equation}\label{stopped}
 C H^{2a-1}K_*\,\sigma^{a(1-a/A)} .
\end{equation}
Here $\Pi$ is fixed before we sum over the balls.

Suppose we have chosen at most $d$ affinely independent velocities
and retained balls of total $\mathcal E$-mass at least $(2H)^{-C}K_*$.
Fix a hyperplane $\Pi$ through these velocities, arbitrary at the first
step. Choose $\sigma$ to be an inverse power of $2H$ so small that
the right side of \eqref{stopped} is at most $(2H)^{-C}K_*/2$.
Thus at least half the retained mass lies on balls with
$T_{I_\Pi}\geq\sigma T$ at the center.

For each such ball $B$, let $\mathcal G(B)$ consist of the caps in $I_\Pi$ for
which $T_\theta\geq \sigma m_\theta T/2$ at the center. There,
\[
 \frac{\sigma T}{2}\leq\sum_{\theta\in\mathcal G(B)}T_\theta
 \leq\left(\sum_{\theta\in\mathcal G(B)}m_\theta\right)^{1-1/a}
       L_0^{1/a}T .
\]
The first inequality uses $\sum_\theta m_\theta=1$. The second follows
from H\"older's inequality and the preceding discard. Thus a cap sampled
with probabilities $m_\theta$ belongs to $\mathcal G(B)$ with probability at least
$(\sigma/2)^{a/(a-1)}L_0^{-1/(a-1)}$. Averaging with weights
$\mathcal E(B)$ fixes one cap that works on balls of total mass
$\gtrsim H^{-C}K_*$. Retain these balls and repeat. Each choice
may increase the exponent of $H$. All $d+1$ choices, however, are
made once, before the iteration in \eqref{two-depths}. The resulting
velocities have the required separation, with a bound for the
exponent depending only on the fixed parameters.

Apply \eqref{bad} to all the fine caps on the union of the retained balls.
Bounded overlap gives $\int T^a\gtrsim H^{-C}K_*$ on this union. Moreover
$T_{\theta_i}/m_{\theta_i}\gtrsim H^{-C}T$ there for every chosen cap, by
slow variation. Hence
\[
 \int\prod_{i=1}^{d+1}(T_{\theta_i}/m_{\theta_i})^{a/(d+1)}
 \gtrsim H^{-C} K_* .
\]

Finally apply \eqref{sample} with $r=d+1$ and $q=a$. In the $i$th
factor average the translates
\[
 G_i(z)=\frac{F_{\theta_i}(z-y_i)}{\sqrt{m_{\theta_i}}}
\]
against the tube kernel of $\theta_i$ in $y_i$. Then
$\E_i|G_i|^2=T_{\theta_i}/m_{\theta_i}$ and
$\int|G_i|^{2a}\leq K_*$ for every translate. It follows that
\[
 H^{-C}K_*\lesssim K_*^{1-(a-1)/d}
 \left(\int\prod_{i=1}^{d+1}\E_i|G_i|^{2a/(d+1)}\right)^{(a-1)/d}.
\]
By Fubini the integral in parentheses is an average of the
left-hand side of \eqref{tuple}. A choice of the translations
therefore gives \eqref{tuple}, with a possibly larger $C$.
\end{proof}

\subsubsection{Iteration on the transverse caps}
We complete the proof of Proposition~\ref{prop:two-depths} by
alternating ball inflation and local orthogonality.
\begin{proof}
Choose waves of total mass one with $\int |F|^{2a}\geq K_*/2$.
If the narrow balls have total $\mathcal E$-mass at least $K_*/4$,
the definition of narrowness and Proposition~\ref{prop:narrow} give
\[
 K_*\lesssim\left(\sum_Q\|F_Q\|_{2a}^2\right)^a
 \leq\max_Q K_Q .
\]
This gives \eqref{two-depths}. Otherwise the broad balls have total
$\mathcal E$-mass at least $K_*/4$. Apply Proposition~\ref{prop:transverse}.
Within each $\theta_i$, translate all terminal waves by $z_i$ and
divide them by $\sqrt{m_{\theta_i}}$. We retain $F_\omega$ for the
resulting sums. Each of the $d+1$ families now has mass one.
Let $\mathcal B$ have columns $(-\nabla\phi(c_{\theta_i}),1)$.
Subtract the first column from the others. The absolute determinant
is the product of the $d$ successive distances to the preceding
affine spans, each at least $s$. The cofactor formula gives
\[
 \|\mathcal B\|\lesssim1,\qquad |\det \mathcal B|\gtrsim s^d,\qquad
 \|\mathcal B^{-1}\|\leq 2^D.
\]

The change of coordinates magnifies angular errors by at most $2^D$.
This explains the choice $k_0=4D$ in the selection of the caps.
In the coordinates $z=\mathcal B y$ write
\[
 \langle F_\omega\rangle_{u,r}(y)
   =\big(w_r*|F_\omega(\mathcal B\,\cdot)|^u\big)(y)^{1/u}.
\]
For $k_0\leq j$ up to the rescaled terminal depth, normalize the
integral by $K_*$ and write
\[
 X_u(j,r)=\frac{|\det \mathcal B|}{K_*}\int_{\R^{d+1}}\prod_{i=1}^{d+1}
 \left(\sum_{\omega\subseteq\theta_i}\langle F_\omega\rangle_{u,r}^2
 \right)^{a/(d+1)}\,\mathrm{d}y,
\]
where each sum is over cubes at depth $j$.
The change $z=\mathcal B y$ acts on frequencies by $\mathcal B^T$.
After modulation the bandwidth in $y$ is $O(2^{-k_0})$ since
$\|\mathcal B\|\lesssim1$. Bernstein's inequality and \eqref{tuple}
therefore give $X_2(k_0,2^{k_0})\gtrsim H^{-C}$. The Jacobian
occurs only in the outer integral.

At the other extreme, H\"older's inequality in $y$ and Minkowski's
inequality within each family give, at every depth $j$ under consideration,
\[
 X_{2a}(j,r)
 \leq\frac{1}{K_*}\prod_{i=1}^{d+1}
 \left(\sum_{\omega\subseteq\theta_i}\|F_\omega\|_{2a}^2\right)^{a/(d+1)}
 \leq\max_{\omega\text{ at depth }j}\frac{K_\omega}{K_*}.
\]
Here the averages are normalized and each family has mass one.

\emph{Ball inflation.}
The quadratic mean permits us to pass to finer caps. We therefore
choose the least $u\geq2$ such that $2a/((d+1)u)\leq 1/d$, the
exponent in the multilinear Kakeya inequality. Thus
\[
 u=\max\{2,2ad/(d+1)\},\qquad
 \frac1u=\frac{\beta_*}{2}+\frac{1-\beta_*}{2a}.
\]
For $u>2$ this is the interpolation parameter in
the proof of \cite[Proposition~6.3(b)]{BD15} with $p=2a$ in
$\R^{d+1}$. For $u=2$ no interpolation is needed. We use ball
inflation as in \cite{BDG} and \cite[Theorem~9.2]{BD17}. To avoid
a loss in the ratio of the radii, we retain the individual tube
weights and use Guth's endpoint multilinear Kakeya inequality
\cite[Theorem~1.3]{G}. For the near-endpoint estimate see \cite{BCT}.
For $\rho=2^{2j}$ we claim
\begin{equation}\label{inflate}
 X_2(j,r)\leq X_u(j,r)\lesssim X_u(j,\rho),\qquad 2^j\leq r\leq\rho .
\end{equation}
The first inequality follows from monotonicity of the local means.
For the second, observe that the vector
$v_\omega=\mathcal B^{-1}(-\nabla\phi(c_\omega),1)$ lies within
$O(2^{-3D})$ of the corresponding coordinate unit vector. Indeed,
the velocity changes by $O(\Lambda 2^{-k_0})$ inside $\theta_i$
and $\|\mathcal B^{-1}\|\leq2^D$. For a frequency $(\xi,\tau)$ of $F_\omega$,
Taylor's formula gives
\[
 \big|\tau-\phi(c_\omega)-\nabla\phi(c_\omega)\cdot(\xi-c_\omega)\big|
 \lesssim 2^{-2j}+s_*^2\lesssim \rho^{-1}.
\]
In particular, there is no factor $2^D$ in the axial bandwidth.
After modulation, the frequency in the direction $v_\omega$ is
\[
 v_\omega\cdot\mathcal B^T(\xi-c_\omega,\tau-\phi(c_\omega))
 =\tau-\phi(c_\omega)-\nabla\phi(c_\omega)\cdot(\xi-c_\omega)
 =O(\rho^{-1}).
\]
Apply the one-dimensional Bernstein inequality to the demodulated
$F_\omega(\mathcal B\,\cdot)$ along $v_\omega$, then Jensen's inequality and
convolution with $w_r$. For $H_\omega=\langle F_\omega\rangle_{u,r}^u$
this gives
\[
 H_\omega(y)\lesssim\int_{\R} H_\omega(y-\rho t v_\omega)
                    \frac{\mathrm{d}t}{(1+|t|)^{L'+2}},
\]
where $L'>d+1$ is the decay order of the ball kernels.
Fix $y\in B(y_0,\rho)$. Since $H_\omega$ varies by at most a fixed
factor on balls of radius $r$, we may average also over the transverse
$r$-disk. Writing $\pi_\omega$ for projection onto $v_\omega^\perp$,
we obtain
\[
 H_\omega(y)\lesssim
 (\rho/r)^d\int_{|\pi_\omega(y-z)|\leq r}
 H_\omega(z) w_\rho(z-y_0)\,\mathrm{d}z .
\]
Indeed $|v_\omega|\sim1$ and the change of variables from the line
and disk gives a density bounded by
$C\rho^{-1}r^{-d}(1+|z-y_0|/\rho)^{-L'}$.
This is a superposition of radius $r$ tubes of total weight at most
$C(\rho/r)^dA_\omega$, where
$A_\omega=\langle F_\omega\rangle_{u,\rho}(y_0)^u$, since
$w_\rho*w_r\lesssim w_\rho$ for $r\leq\rho$.

In each family, H\"older's inequality for $u\geq2$ gives
\[
 \left(\sum_\omega H_\omega^{2/u}\right)^{u/2}
 \leq\left(\sum_\omega A_\omega^{2/u}\right)^{u/2-1}
      \sum_\omega A_\omega^{2/u-1}H_\omega ,
\]
where zero terms are omitted. The sum of the weights in the resulting
tube family is bounded by
\[
 C(\rho/r)^d\left(\sum_\omega A_\omega^{2/u}\right)^{u/2}.
\]
Discretize $z$ in cubes of side $r$ and enlarge the radii by a fixed
factor. Each tube in the $i$th family $\mathcal T_i$ makes an angle
$O(2^{-3D})$ with the $i$th axis. Scaling Guth's inequality gives
\[
 \av_{B(y_0,\rho)}
 \prod_{i=1}^{d+1}\left(\sum_{T\in\mathcal T_i}c_T\ind_T\right)^{1/d}
 \lesssim\left(\frac r\rho\right)^{d+1}
 \prod_{i=1}^{d+1}\left(\sum_{T\in\mathcal T_i}c_T\right)^{1/d}.
\]
For rational coefficients this follows by repetition. The general
case follows by monotone convergence. The $d+1$ factors $(\rho/r)^d$, each raised
to the power $1/d$, cancel $(r/\rho)^{d+1}$. Apply H\"older on the
ball with normalized measure to lower $1/d$ to $2a/((d+1)u)$. Thus
\[
 \av_{B(y_0,\rho)}\prod_{i=1}^{d+1}
  \left(\sum_{\omega\subseteq\theta_i} H_\omega^{2/u}\right)^{a/(d+1)}
 \lesssim\prod_{i=1}^{d+1}
  \left(\sum_{\omega\subseteq\theta_i} A_\omega^{2/u}\right)^{a/(d+1)}.
\]
Integrating in $y_0$ proves \eqref{inflate}.

\emph{The induction step.}
Put $r_0=2^{k_0}$ and $r_{i+1}=2^{2k_i}$. Then
$r_{i+1}=2^{k_{i+1}+D}$ and $2^{k_i}\leq r_i\leq2^{2k_i}$.
On the larger ball majorize the averaging kernel by a comparable
kernel with compact Fourier support. The Fourier uncertainty in
the original variables is at most
\[
 C\|\mathcal B^{-1}\|/r_{i+1}\leq C2^{D-2k_i}=C2^{-k_{i+1}} .
\]
This explains the choice of $k_{i+1}$. Each cube at that depth can
pair with at most a bounded number of neighbors in the local quadratic
integral. Thus for each $\omega$ at depth $k_i$,
\[
 \langle F_\omega\rangle_{2,r_{i+1}}^2
 \lesssim \sum_{\substack{\omega'\subset\omega\\
                     \mathrm{depth}(\omega')=k_{i+1}}}
             \langle F_{\omega'}\rangle_{2,r_{i+1}}^2.
\]
After \eqref{inflate}, interpolate the local means between
$2$ and $2a$ and decouple the quadratic factor at depth $k_{i+1}$.
H\"older's inequality in the sums of squares and in $y$ gives
\[
 X_2(k_i,r_i)\lesssim X_2(k_{i+1},r_{i+1})^{\beta_*}
                         X_{2a}(k_i,r_{i+1})^{1-\beta_*}.
\]
If $\beta_*=1$ omit the second factor. Use $X_{2a}\leq1$ until
the last depth, where we use $X_2\leq X_{2a}$ and retain the ratio
of the linear constants. Starting with $X_2(k_0,r_0)\gtrsim H^{-C'}$
and taking $C_J=C^{1+\beta_*+\cdots+\beta_*^{J-1}}$ after increasing
$C$, we obtain
\[
 H^{-C'}\leq C_J
 \left(\max_{\omega\text{ at depth }k_J}\frac{K_\omega}{K_*}
 \right)^{\beta_*^J}.
\]
Only the initial selection of caps contributes to the exponent of $H$.
This proves the second alternative in \eqref{two-depths}.
\end{proof}

\subsection{Completion of the equal-width estimate}\label{sec:late}

\subsubsection{The two scales}
Fix $a$. If the equal-width assertion of Proposition~\ref{sparse}
fails for $q=a$, take this value of $q$. Otherwise assume that
it fails for some $1<q<a$ and fix such a $q$. Thus in the latter
case the unweighted estimate is available for all fixed choices of
the support and covering constants.

Use the sequence in \eqref{record} for this pair of exponents and put
$s=2^{-j_0}$. We shall find widths $s>\ell>h$ such that $S$ at
width $\ell$ tends to zero in probability, while at width $h$ no
limiting law of $S$ has an atom at zero.
For $q=a$ take the widths from Lemma~\ref{lem:delay},
\[
 \ell=s2^{-\lfloor4R/5\rfloor},\qquad h=s2^{-R}.
\]
The first assertion is \eqref{delay}. At width $h$ every limiting
law gives mass at least $1/2$ to $[1/2,1]$ by the choice of $R$.
Lemma~\ref{lem:atom} gives the second assertion.

For $q<a$ put
\[
 \ell=2^{-\lfloor(k+j_0)/2\rfloor},\qquad h=s_* .
\]
At width $h$ we have $S=1$. To prove convergence to zero in
probability at width $\ell$, suppose to the contrary that for some
$\eta_0>0$, along a subsequence, a set of paths of mass bounded below
satisfies $S\geq\eta_0$ at width $\ell$. By \eqref{jstart} we may
also require $S\leq\eta$ at width $s$, for any fixed $\eta>0$.

Rescale an occupied $s$-cube to unit size. On balls $B$ of radius
$s/s_*$ the terminal weights are comparable to their central values.
As in Subsection~\ref{sec:early}, apply the unweighted equal-width
estimate to the sum localized by $\chi_B$ down to width
$C\sqrt{s_*/s}$. The cost is $M^{o(1)}$ since at most $M$
hyperplanes cover the ancestors. A bounded number of subdivisions
takes us to width $\ell/s$.

Write $w$ for the retained part of the $s$-cube and $v$ for its
descendants at width $\ell$. In \eqref{persp} use
$X_v=\|\chi_B F_v\|_{2a}^2$, weights $W_v(z_B)$ and masses $m_v/m_w$.
By \eqref{tube} and the decay of the windows,
$\sum_B|\chi_B(z)|^{2a}W_v(z_B)^{q-a}\lesssim W_v(z)^{q-a}$. Hence
\[
 \begin{aligned}
 \int\frac{|F_w|^{2a}}{W_w^{a-q}}
 &\leq M^{o(1)}\sum_{v\subseteq w}(m_v/m_w)^{1-q}
              \int\frac{|F_v|^{2a}}{W_v^{a-q}}\\
 &\leq M^{o(1)}K(\lfloor M^{1-\eta_0}\rfloor)m_w^q .
 \end{aligned}
\]
Indeed, each $v$ has at most $M^{1-\eta_0}$ labels and
$\sum_{v\subseteq w}(m_v/m_w)^{1-q}m_v^q=m_w^q$.
By Lemma~\ref{lem:cover} the $s$-cubes require only
$O(M^\eta\log(2M))$ hyperplanes. Apply the weighted estimate on
each hyperplane and the triangle inequality over hyperplanes.
By \eqref{record} the integral is at most
$M^{(2a-q)\eta-\alpha\eta_0/2+o(1)}K(M)$. Choosing
$(2a-q)\eta<\alpha\eta_0/2$ contradicts \eqref{extreme}.

\subsubsection{A gain for separated groups}
In either case fix a tolerance for the mass to be discarded and
then a small separation constant $\kappa_0>0$. Pass to a subsequence
on which the law at width $h$ converges. First choose $\eta_0>0$
and then $\eta>0$ arbitrarily small. Within the prescribed tolerance
we may retain just the paths satisfying $S\leq\eta$ at width $\ell$
and $S\geq\eta_0$ at width $h$.

Consider two retained $\ell$-cubes at distance at least $\kappa_0s$
between their centers. Normalize each sum to mass one. For $q=a$,
\[
 \frac{\ell^2}{\kappa_0 s}=o(h).
\]
Since each retained $h$-cube has at most $M^{1-\eta_0}$ labels,
Lemma~\ref{lem:finer} bounds the mixed integral by
$D_0\lesssim K(\lfloor M^{1-\eta_0}\rfloor)$. For $q<a$ we have
$\ell^2\leq2ss_*$, so \eqref{sep} gives $D_0\lesssim\kappa_0^{-a/2}$.
In either case \eqref{record} gives $D_0/K(M)\leq M^{-\alpha\eta_0/4}$
for all large $M$. The exponent is independent of $\eta$.

Suppose each of two families of $\ell$-cubes is covered by a single
hyperplane, possibly different for the two families. Write $U,V$ for
their sums and form $T_U,T_V$ at width $\ell$. The original weight
sum $W$ dominates both weight sums and is comparable to its central
value on spatial balls of radius $1/\ell$ by \eqref{tube} with $u=0$.
Using $\beta=(a-1)/(A-1)$ as in the gap case, we claim that
\begin{equation}\label{pull}
 \int\frac{|UV|^a}{W^{a-q}}
 \lesssim K(M)^\beta\left(\int\frac{(T_UT_V)^{a/2}}{W^{a-q}}\right)^{1-\beta}.
\end{equation}
Apply H\"older's inequality, using the single-hyperplane bound
\eqref{extra} on each side with exponent $\beta/2$.
The remaining factor is
\[
 \left(\int\frac{|UV|(T_UT_V)^{(a-1)/2}}{W^{a-q}}\right)^{1-\beta}.
\]
At fixed time, apply Cauchy--Schwarz on spatial balls of radius $1/\ell$.
Local $L^2$ orthogonality bounds the mean squares of $U$ and $V$ by
constant multiples of $T_U$ and $T_V$ at the ball center. Slow variation
of these functions and of $W$ gives \eqref{pull} upon summing over the
balls. If every pair of $\ell$-cubes from opposite families has the
separation required above, \eqref{pair-average} and \eqref{pull} give
\[
 \frac1{K(M)}\int\frac{|UV|^a}{W^{a-q}}
 \lesssim\left(\frac{D_0}{K(M)}\right)^{(q-1)(1-\beta)}
 \leq M^{-\alpha\eta_0(q-1)(1-\beta)/4} .
\]

\subsubsection{Splitting the mass}
Group the centers of the $\ell$-cubes using a randomly translated grid
of side $s$. By averaging, we can discard the centers within $\kappa_0s$
of a grid boundary at a cost of at most $C\kappa_0$ in mass.
Each group, including all terminal centers in its $\ell$-cubes, lies in
a ball of radius $\sqrt d\,(s+\ell)/2\leq\sqrt d\,s$. Its mass is therefore
at most $1/2$ by the choice of $j_0$. Distinct groups are separated by
at least $\kappa_0s$.

Make the total discarded mass less than $1/8$. Collect whole groups
until their mass first reaches $1/4$. Their mass is at most $3/4$,
and the remaining groups have mass between $1/8$ and $3/4$.

By Lemma~\ref{lem:cover}, the $\ell$-cubes on either side can
be assigned to $O(M^\eta\log(2M))$ hyperplanes. Apply the last estimate
to each pair of hyperplane families. The triangle inequality in
$L^a(W^{q-a})$ costs at most $M^{2a\eta+o(1)}$ in the mixed integral.
Choose $8a\eta<\alpha\eta_0(q-1)(1-\beta)$. The mixed integral
is then $o(K(M))$, whereas the pure terms in \eqref{sum} contribute at most
$(3/4)^{q-1}K(M)$, since the two masses sum to at most one.
If the total discarded mass is $\tau$, the triangle inequality and
near equality now give
\[
 1\leq (3/4)^{(q-1)/(2a)}+\tau^{q/(2a)}+o(1).
\]
Choosing the mass tolerance and $\kappa_0$ sufficiently small in
terms of $a,q$ gives a contradiction. This proves the equal-width
assertion of Proposition~\ref{sparse}.

\subsection{Combining caps of different widths}\label{sec:widths}

Fix the Hessian bounds, the cap and weight parameters, the covering
constant $C_1$ and the interior margin $\kappa$. Let $J_k(M)$ be
the optimal integral constant in Proposition~\ref{sparse} for families
with width ratio at most $2^k$, uniformly over admissible phases.
It is finite by the equal-width estimate and the triangle inequality
over the levels.

Normalize the total mass to one and choose a median $r$ among
the occupied widths with respect to this mass. Apply the equal-width estimate to the
ancestors at width $r$ of all finer caps. The weights of the coarser
caps may vary considerably on spatial balls of radius $1/r$. This
leads us to estimate their sum on sublevel sets of the weight.
All spatial convolutions in this subsection are taken at fixed time.

\subsubsection{A local square estimate for the coarser caps}
Let $U$ be a sum over caps of widths $s_i\geq r$ satisfying the
disjointness and interior support conditions, with total weight $W_U$. Put
\[
 G_U=\sum_i \mu_i^{1-q}\frac{|f_i|^{2a}}{W_i^{a-q}} .
\]
Thus $\int G_U=\sum_i\mu_i\leq1$. For each spatial ball $B$ of radius $1/r$
with center $x_B$ and every $u>0$ we have
\begin{equation}\label{shallow}
 \av_B\ind_{\{W_U\leq u\}}|U|^2
 \lesssim u^{(a-q)/a}(w_{1/r}*G_U)(x_B)^{1/a}.
\end{equation}
Let $g\in L^2(\R^d)$ vanish outside $E=B\cap\{W_U\leq u\}$,
which we may assume nonempty. By the interior support condition,
there is a real smooth cutoff $\chi$ supported in the open unit cube
centered at zero such that the multiplier $Q_i$ with symbol
$\chi((\xi-c_i)/s_i)$ fixes $f_i$. Thus
$\langle U,g\rangle=\sum_i\langle f_i,Q_i g\rangle$.
For each $x$ group the indices by
$2^j\leq1+s_i\dist(x,E)<2^{j+1}$. Comparison with a common nearby
point of $E$ gives $\sum_{\rm group} W_i(x)\lesssim 2^{Cj}u$.
Indeed, we may compare all weights with their values at the same
point $y\in E$ and let $|x-y|$ decrease to $\dist(x,E)$.
Since $\sum_i\mu_i\leq1$, H\"older's inequality gives
\[
 \sum_{\rm group}|f_i Q_i g|
 \lesssim 2^{Cj}u^{(a-q)/(2a)}G_U^{1/(2a)}
 \left(\sum_{\rm group}|Q_i g|^2\right)^{1/2}.
\]
The group is empty outside $C2^j B$. On this dilate the $L^{2a}$ norm
of $G_U^{1/(2a)}$ is bounded by
$C2^{Cj}(|B|(w_{1/r}*G_U)(x_B))^{1/(2a)}$.

For $j=0$ the square function has $L^2$ norm at most $C\|g\|_2$
by disjointness of the multiplier supports. For $j\geq1$ only
$O(1)$ dyadic widths occur at each $x$. For a fixed width $s$ we
use the local square function estimate of Rubio de Francia
\cite[proof of Theorem~A, (2)]{Rubio}, cf.~\cite[(6.46)--(6.47)]{Yang26}.
We recall the argument to make the uniformity in $s$ clear.
Write $c_i/s=n_i+\alpha$ with distinct $n_i\in\mathbb Z^d$. Then
$Q_i g(x)$ is the $(-n_i)$th Fourier coefficient of the
periodization of $\check\chi(v)\exp(2\pi i\alpha\cdot v)g(x-v/s)$.
By Parseval and Cauchy--Schwarz in the sum over translates of the
centered unit cube $Q$, for every $N>0$ we have
\[
 \sum_{s_i=s}|Q_i g(x)|^2
 \lesssim_N\int_{\R^d}
 \frac{|g(x-v/s)|^2}{(1+|v|)^{d+2N}}\,\mathrm{d}v
 \lesssim_N\sum_{k\geq0}2^{-2Nk}
        \av_{x+(2^k/s)Q}|g|^2 .
\]
The first estimate uses the rapid decay of $\check\chi$. The second
follows by splitting the integral into dyadic dilates of $Q$.
Since $s\dist(x,E)\geq2^j-1$, only $k\geq j-O_d(1)$ contribute.
The square function of the group is thus at most
$C_N2^{-Nj}\mathcal M(|g|^2)^{1/2}$, where $\mathcal M$ is the
spatial maximal operator. Its weak $L^2$ norm is at most
$C_N2^{-Nj}\|g\|_2$ by the weak $(1,1)$ maximal theorem.
On $C2^j B$ its $L^{(2a)'}$ norm costs a further factor
$C|2^j B|^{1/2-1/(2a)}$, since $(2a)'<2$. Taking $N$ large and
summing the pairings yields
\[
 |\langle U,g\rangle|
 \lesssim |B|^{1/2}u^{(a-q)/(2a)}(w_{1/r}*G_U)(x_B)^{1/(2a)}\|g\|_2 .
\]
Duality proves \eqref{shallow}.

\subsubsection{Splitting at a median width}
Write $U$ for the sum over widths greater than $r$ and $V$ for the sum
over widths less than $r$. We first estimate the mixed term when the
velocities of the ancestors of $V$ at width $r$ lie within $O(r)$ of
one hyperplane. We may take either the full sum at the finer widths
or a subfamily. Suppose both sums are nonempty. For each ancestor
$v$ the integral of its sum with its own weight is at most
$J_k(M)m_v^q$. This uses only the original parameters. At width
$r$ the single-hyperplane estimate allows any fixed enlargement
of these parameters. Form $T_V$ at this width. By \eqref{extra}
with $A$ as in \eqref{raised-exponent} and by \eqref{persp},
\[
 \int \frac{|V|^{2A}}{T_V^{A-a}W_V^{a-q}}
 +\int \frac{T_V^a}{W_V^{a-q}}\lesssim J_k(M) .
\]
For $q<a$, integrate \eqref{shallow} at fixed time against
$(a-q)(u+W_V(x_B))^{q-a-1}\,\mathrm{d}u$ on $u>0$. This gives
\[
 \av_B\frac{|U|^2}{(W_U+W_V(x_B))^{a-q}}
 \lesssim (w_{1/r}*G_U)(x_B)^{1/a} W_V(x_B)^{(q-a)(1-1/a)}.
\]
The indicator integrates to the weight on the left. Scaling $u$ by
$W_V(x_B)$ gives the power on the right. For $q=a$ simply
let $u\to\infty$ in \eqref{shallow}. Since $W\geq W_U+W_V$ and
$T_V,W_V$ vary by at most a fixed factor on $B$, summing over a
boundedly overlapping cover and applying H\"older's inequality in
space and time gives
\[
 \int\frac{|U|^2T_V^{a-1}}{W^{a-q}}
 \lesssim\left(\int G_U\right)^{1/a}
 \left(\int\frac{T_V^a}{W_V^{a-q}}\right)^{1-1/a}
 \lesssim J_k(M)^{1-1/a}.
\]
Interchange $U$ and $V$ in \eqref{xyz}. Using the higher moment
of $V$ and $\int |U|^{2a}/W^{a-q}\leq J_k(M)$ gives
\[
 \int\frac{|UV|^a}{W^{a-q}}\lesssim J_k(M)^{1-\vartheta/a}.
\]

First let $M=1$. All the ancestors of $V$ satisfy the required
velocity constraint by \eqref{hessian}. If $J_k(1)$ is unbounded,
choose near extremizers along a sequence with $J_k(1)\to\infty$.
The equal-width estimate bounds the contribution at width $r$ by $O(1)$.
Each of $U,V$ has mass at most $1/2$ by the choice of $r$.
The mixed integral is $o(J_k(1))$, so \eqref{sum} and the triangle
inequality give $1\leq 2^{1-q}+o(1)$, a contradiction.
Grouping by hyperplane as in Subsection~\ref{sec:records}, we conclude
\[
 J(M):=\sup_k J_k(M)\lesssim M^{2a-q}.
\]

If its growth exponent $\alpha$ is positive, choose record values and
near extremizers as in \eqref{record}. The equal-width estimate again
makes the median level negligible. Assign one hyperplane index to each
terminal cap. At width $r$ first consider the ancestors $v$ of finer
caps with $M(v)\leq M^{1-\eta}$, where $0<\eta<1$. Apply the equal-width
estimate to these ancestors and then use $J(\lfloor M^{1-\eta}\rfloor)$
inside each of them. Their total integral is at most
\[
 M^{o(1)}J(\lfloor M^{1-\eta}\rfloor)
 \leq M^{-\alpha\eta/2+o(1)}J(M).
\]
For the remaining ancestors apply the proof of Lemma~\ref{lem:cover}
with the full set of labels as the underlying finite set. Each
ancestor is covered by all labels of its descendants, since the
center estimate there holds with the width of the individual
descendant in place of $s_*$. We obtain a cover by
$O(M^\eta\log(2M))$ hyperplanes, without requiring a common
dyadic ancestor.
Assign each ancestor to one of these hyperplanes. Apply the mixed
estimate to each group and use $J_k(M)\leq J(M)$. By the triangle
inequality in $L^a(W^{q-a})$, the total mixed integral is bounded by
\[
 M^{a\eta+o(1)}J(M)^{1-\vartheta/a}=o(J(M))
\]
provided $a^2\eta<\alpha\vartheta$. Removing the median width and
the discarded subtrees costs $o(J(M)^{1/(2a)})$ in norm.
The two remaining masses are at most $1/2$, so \eqref{sum} again
gives $1\leq2^{1-q}+o(1)$. This proves Proposition~\ref{sparse}.

\section{Removal of the loss and completion of the induction}\label{lift}

Let $K$ be the least constant in \eqref{ineq} for at most $N$ caps
of equal width, as in Subsubsection~\ref{sec:split} with $d_0=d$. Fix $A$
as in \eqref{raised-exponent}. The following estimate is the main
result of this section.

\begin{prop}\label{prop:gain}
Let $U$ and $V$ be sums over two disjoint collections of caps of
width $s_*$ with at most $N$ caps altogether. Suppose that the
centers in $U$ have diameter at most $s$ and are at distance at
least $\kappa_0s$ from those in $V$, where $s>0$ and $0<\kappa_0\leq1$.
If $m$ is their combined mass, then for every measurable
$W\geq W_U+W_V$ we have
\[
 \int\frac{|UV|^a}{W^{a-q}}\lesssim
 m^q K(\kappa_0^{a/2}K)^{-\delta},
 \qquad \delta=\frac{(q-1)(A-a)}{2A}.
\]
\end{prop}

\begin{proof}[Proof of Proposition~\ref{uniform}]
In view of Subsection~\ref{sec:base} and Lemma~\ref{proper} only the
case $d_0=d$ remains. If $K$ were unbounded, the two sums constructed in
Subsubsection~\ref{sec:split} would satisfy the hypotheses of
Proposition~\ref{prop:gain} with fixed $\kappa_0$ and $m\leq1$.
Since $\delta>0$, this gives \eqref{mixed}. The contradiction
following \eqref{mixed} completes the induction.
\end{proof}

\subsection{Choice of scale}
We turn to the proof of Proposition~\ref{prop:gain}. We may assume
that both sums are nonzero. By monotonicity it suffices to take
$W=W_U+W_V$. Replacing $(f_i,W_i)$ by $(m^{-1/2}f_i,m^{-1}W_i)$
we may assume $m=1$. If $\kappa_0^{a/2}K\leq2$, Cauchy--Schwarz suffices.

Suppose first that $s/s_*\leq C\kappa_0^{-2}$ for a sufficiently
large fixed $C$. There are $O(\kappa_0^{-2d})$ centers in $U$.
Assigning one hyperplane to each velocity and applying
Proposition~\ref{sparse} with $\varepsilon=a\delta/(2d)$ gives
\[
 \int\frac{|U|^{2a}}{W^{a-q}}\lesssim\kappa_0^{-a\delta}.
\]
Cauchy--Schwarz and the bound $K$ for $V$ give the assertion,
since $\delta<1/2$.

We may thus suppose $s/s_*>C\kappa_0^{-2}$. Subtract the tangent
plane at a center in $U$ as in Subsection~\ref{sec:prelim}. All the
terminal velocities in $U$ are now $O(s)$. We impose no restriction
on the diameter of the centers in $V$.

We shall apply \eqref{xyz} with the higher moment on $U$.
The splitting frequency for the square function is determined
by two requirements. For the low frequencies we want
$\ell^2\leq ss_*$ in Lemma~\ref{lem:sep}, while at frequencies
$|h|\geq\ell$ the error $O(ss_*)$ due to localization must be
absorbed by $O(\ell|h|)$. This leads us to take
$\ell=(ss_*)^{1/2}$. In particular $\ell\leq C^{-1/2}\kappa_0s$.

\subsection{A simplicial partition in velocity space}

Let $\mu$ assign to each terminal velocity in $U$ and $V$ the mass
of its cap. This is a probability measure. We keep it fixed when
we subsequently divide $U$ into subfamilies.
For $0<\sigma<1/2$ there is a union $\Gamma$
of $M\lesssim_d\sigma^{-d}$ affine hyperplanes such that for every
hyperplane $H$,
\begin{equation}\label{net}
 \mu\{v:\dist(v,\Gamma)>\ell+\dist(v,H)\}\leq\sigma .
\end{equation}
We use Matou\v{s}ek's partition theorem~\cite[Theorem~3.1]{Mat}.
Take $R=\lceil(C/\sigma)^d\rceil$ with $C$ sufficiently large.
Approximate $\mu$ on the same velocities by rational masses within
$\sigma/2$ in total variation. Choose a common denominator $N_0$ divisible
by $R$, with $N_0/R\geq2$, and replace each velocity by the corresponding
number of distinct points within $\ell/4$ of it. The theorem partitions
these $N_0$ points into classes of size at least $N_0/R$ and less than $2N_0/R$, each
contained in a relatively open simplex. Each hyperplane crosses
$O_d(R^{1-1/d})$ simplices. Here crossing means meeting the simplex
without containing it.

Include in $\Gamma$ the facet hyperplanes of every full-dimensional
simplex and one containing hyperplane for each lower-dimensional simplex.
For a point $x$ in a full-dimensional simplex not crossed by $H$, the
segment from $x$ to its projection on $H$ meets the boundary. Thus
$\dist(x,\Gamma)\leq\dist(x,H)$, which also holds in the lower-dimensional
simplices. The classes of the crossed simplices contain at most
$O_d(R^{-1/d})N_0\leq\sigma N_0/2$ points in total. Returning the points to their
velocities changes each distance by at most $\ell/4$. The total variation
error now gives \eqref{net}.

For each terminal center $c$ in $U$ choose the largest width
$r\in\{\ell,2\ell,4\ell,\ldots\}$ satisfying
$C_*r\leq\dist(\nabla\phi(c),\Gamma)$. Take $r=\ell$ if there is no
such width. Here $C_*$ is a large constant to be fixed below. We
construct the cubes in the original spatial frequency coordinates.
If $r_{\max}$ is the largest chosen width, take the translations
$0,r_{\max}/3,2r_{\max}/3$ in each coordinate. They remain equally spaced modulo
every dyadic subscale, since two is invertible modulo three. Thus for
each center we can choose a grid in which its distance to the boundary
of its cube of width $r$ is at least $r/3$.

Color the cubes according to the chosen translation and the parity of
$\log_2(r/\ell)$. This requires only a fixed number of colors.
If two intersecting cubes of the same color have widths $r\geq4r'$,
the distances of the assigned velocities to $\Gamma$ differ by at
least $C_*r/2$. Both assigned centers lie in the larger cube by
dyadic nesting. Their velocities thus differ by at most
$\Lambda\sqrt d\,r$. Taking $C_*>2\Lambda\sqrt d$ shows that the
distinct cubes in each color class are pairwise disjoint. In a cube
of width $r$ the spatial Fourier support stays at distance at least
$r/3-C_0s_*\geq r/8$ from the boundary by the choice of $C$.
After rescaling $\ell$ to one, each class thus
satisfies the grid and interior support assumptions of
Proposition~\ref{sparse} with $\kappa=1/8$. If $c_D$ is the center
of a chosen cube $D$ of width $r_D$, then
\[
 \dist(\nabla\phi(c_D),\Gamma)\leq(2C_*+\Lambda\sqrt d)\,r_D .
\]
Group the terminal caps by the cube assigned to their centers and
let $U_D,W_D,m_D$ denote the corresponding sum, weight and mass.
In particular $W_D=\sum_{i\mapsto D} W_i$ satisfies \eqref{tube}
at width $r_D$, since $s_*\leq r_D$ and
$|\nabla\phi(c_i)-\nabla\phi(c_D)|\lesssim r_D$.
It suffices to prove the estimate of Proposition~\ref{prop:gain}
with $m=1$ for each of the at most $2\cdot3^d$ colors. We retain
the notation $U$ for one color, leaving $V,W,\mu$ unchanged.

\subsection{High spatial frequencies}

For this color take tube averages at the assigned widths,
\[
 Y_D=P_D|U_D|^2,\qquad Y=\sum_D Y_D,\qquad W_U=\sum_D W_D .
\]
We use two orders of decay for the tube kernels. Choose the order
at width $\ell$ in the next subsection larger than $d+1+B$.
Take the order of $P_D$ larger than this order plus $d+1$, so that
it absorbs the polynomial variation of the averages at width $\ell$.
Apply the unequal-width assertion of Proposition~\ref{sparse} at
$(A,q)$ to the cubes $D$. In this application the auxiliary exponent
in Subsections~\ref{sec:records}--\ref{sec:widths} may be any
$A_+$ with $A<A_+<\min\{2,1+2/d,A/(2-A)\}$. At $A_+$ only the
single-hyperplane estimate from the induction in lower dimensions
is required.

The weights in \eqref{extra} are now
$(Y_D^{A-a}W_D^{a-q})^{1/(A-q)}$. They satisfy \eqref{tube} with
fixed parameters, independent of $\sigma$. Since $|U_D|^2\lesssim Y_D$,
\[
 \int\frac{|U_D|^{2A}}{Y_D^{A-a}W_D^{a-q}}
 \lesssim\int\frac{|U_D|^{2a}}{W_D^{a-q}}\leq K m_D^q .
\]
Thus the new mass of $U_D$ is at most $C K^{1/q}m_D$. By
\eqref{extra} we obtain
\[
 \int\frac{|U|^{2A}}{Y^{A-a}W^{a-q}}
 \lesssim_\varepsilon M^\varepsilon
 \left(\sum_D (K m_D^q)^{1/q}\right)^q\leq C_\varepsilon M^\varepsilon K.
\]
The cover in Proposition~\ref{sparse} concerns only the positions
of the caps. In estimating the overlap below we use the original
masses $m_D$. In view of \eqref{xyz} it remains to estimate
$\int Y^{a-1}|V|^2/W^{a-q}$. We separate the high and low spatial
frequencies of $Y$ as in \cite{GMW}.

Let $\Pi$ be a smooth radial multiplier in the spatial variables, zero for
$|h|\leq C_2\ell$ and equal to one for $|h|\geq2C_2\ell$.
Choose $C_2$ large enough that $\Pi Y_D=0$ for $r_D=\ell$.
At each frequency all contributing velocities are within $O(r_D)$
of the same hyperplane. We use \eqref{net} to control their total
mass and prove
\begin{equation}\label{high}
 \int\frac{|\Pi Y|^a}{W_U^{a-q}}\lesssim \sigma^{(q-1)/(3-a)}K .
\end{equation}

Tile physical space by rectangles $B$ with spatial side lengths
$s_*^{-1}$ and time length $(s s_*)^{-1}$. Each of $W_D,W_U$
is comparable to its central value on a rectangle, with at most a
polynomial loss on dilates. Take a Schwartz window $\chi_B$ adapted
to $B$, with compact Fourier support and modulus at least one on $B$.
At the center $z_B$ set
\[
 \pi_D=m_D^{(q-1)/(a-1)}
       \left(W_D(z_B)/W_U(z_B)\right)^{(a-q)/(a-1)} .
\]
H\"older's inequality gives $\sum\pi_D\leq1$.

For any difference $(h,\tau)$ of frequencies in $\supp\widehat U_D$,
\eqref{gradient-diff} at $r=r_D$ gives
\[
 |\tau-\nabla\phi(c_D)\cdot h|\lesssim r_D|h|+s_*^2 .
\]
The averaging operator $P_D$ does not enlarge Fourier support.
Multiplication by $\chi_B$ thickens this support by $O(s_*)$ in
spatial frequency and $O(s s_*)$ in time frequency. Since
$|\nabla\phi(c_D)|\lesssim s+r_D$, the error in the last display
increases by at most $C(s+r_D)s_*$. On the support of
$\widehat{\chi_B \Pi Y_D}$ we have $|h|\gtrsim\ell$, since
$s_*/\ell\leq C^{-1/2}$. As $(s+r_D)s_*\leq\ell^2+r_D\ell
\leq2r_D\ell$, we obtain
\[
 |\tau-\nabla\phi(c_D)\cdot h|\leq C_3r_D|h|.
\]

For $r_D>\ell$ take a smooth conical multiplier $R_D$ equal to one
on this cone and zero outside the cone of twice the width.
For each frequency $(h,\tau)$ with $h\ne0$, consider the hyperplane
$H=\{v:v\cdot h=\tau\}$. If the symbol of $R_D$ is nonzero there,
every terminal velocity assigned to $D$ lies at distance at most
$(2C_3+\Lambda\sqrt d)r_D$ from $H$ and at least $C_*r_D$ from
$\Gamma$. The constant $C_3$ is independent of $C_*$. Choose
$C_*>1+2C_3+2\Lambda\sqrt d$. By \eqref{net}, the sum of the masses
$m_D$ of all contributing cubes is at most $\sigma$. H\"older's
inequality bounds the sum of the corresponding $\pi_D$ by
$\sigma^{(q-1)/(a-1)}$.

For $r_D=\ell$ set $R_D=0$, since $\Pi Y_D=0$. Otherwise $R_D$
fixes $\chi_B\Pi Y_D$. Apply Lemma~\ref{lem:overlap} to
$\chi_B\Pi Y_D/\pi_D$ with weights $\pi_D$ and $u=(1+a)/2$.
The overlap exponent in the lemma is then $(a-1)/(3-a)$.
Dividing by $W_U(z_B)^{a-q}$ and using
$\pi_D^{1-a}W_U(z_B)^{q-a}=m_D^{1-q}W_D(z_B)^{q-a}$, we get
\[
 \int_B\frac{|\Pi Y|^a}{W_U^{a-q}}\lesssim
 \sigma^{(q-1)/(3-a)}\sum_D m_D^{1-q}
 \int\frac{|\chi_B\Pi Y_D|^a}{W_D(z_B)^{a-q}} .
\]
In summing over the rectangles we use
\[
 \sum_B |\chi_B(z)|^a W_D(z_B)^{q-a}\lesssim W_D(z)^{q-a}.
\]
Indeed the rapid decay of the windows absorbs the polynomial variation
of every terminal weight in $W_D$, since the corresponding velocities
are $O(s)$. To remove $\Pi$ we use the terminal width. The multiplier
$1-\Pi$ has a spatial kernel $K_\ell$ rapidly decreasing at scale
$1/\ell$. Since $W_D$ is a sum of terminal weights, \eqref{tube}
with zero time increment gives
\[
 (|K_\ell|*_x W_D^{q-a})(x,t)
 \lesssim W_D(x,t)^{q-a}
 \int_{\R^d}|K_\ell(y)|(1+s_*|y|)^{B(a-q)}\,\mathrm{d}y
 \lesssim W_D(x,t)^{q-a}.
\]
The last inequality uses $s_*\leq\ell$. No upper bound for
$r_D/\ell$ is available. Applying Jensen's inequality to the
normalized kernel $|K_\ell|/\|K_\ell\|_1$ and then to $P_D$, we get
\[
 \int\frac{|\Pi Y_D|^a}{W_D^{a-q}}
 \lesssim\int\frac{Y_D^a}{W_D^{a-q}}
 \lesssim\int\frac{|U_D|^{2a}}{W_D^{a-q}}\leq K m_D^q .
\]
For the second inequality we used \eqref{tube} at the scale of $D$,
and for the last we applied the definition of $K$ to the original
terminal caps. Summing with factors $m_D^{1-q}$ proves \eqref{high}.

\subsection{Low frequencies and the mixed term for the wave sums}

Subdivide each $D$ into cubes $H$ of width $\ell$ and assign
terminal caps by their centers. We take the whole cap even if its
support meets the boundary of $H$. The sums satisfy \eqref{spec}
with a fixed enlargement and the weights inherit \eqref{tube} as
above. Form $T_U=\sum_H P_H|U_H|^2$. We claim
\begin{equation}\label{low}
 |(1-\Pi)Y|\lesssim T_U .
\end{equation}
Apply the low-pass estimate from Subsection~\ref{sec:prelim} to the
$\ell$-cubes in $D$. It gives
\[
 \big|(1-\Pi)(|U_D|^2)\big|\lesssim
 \sum_{H\subseteq D} P_H|U_H|^2 .
\]
When $r_D=\ell$ we take $H=D$, distinguishing the inner average
$P_H$ from the outer average $P_D$. Since $\ell\leq r_D$ and
$|\nabla\phi(c_D)-\nabla\phi(c_H)|\lesssim r_D$, the tube metric of
$H$ is bounded by a constant times that of $D$. The choice of decay
orders gives $P_D P_H|U_H|^2\lesssim P_H|U_H|^2$. Commuting $P_D$
with $1-\Pi$ and summing in $D$ proves \eqref{low}.

\begin{proof}[Conclusion of the proof of Proposition~\ref{prop:gain}]
Apply \eqref{mixed-averages} to \eqref{low}, using the grid of width
$\ell$ for $V$. For the high frequencies apply H\"older and
\eqref{high}, with $W\geq W_U$. As $0<a-1<1$, we get
\begin{align*}
 \int\frac{Y^{a-1}|V|^2}{W^{a-q}}
 &\lesssim\int\frac{T_U^{a-1}|V|^2}{W^{a-q}}+
 \left(\int\frac{|\Pi Y|^a}{W_U^{a-q}}\right)^{(a-1)/a}
 \left(\int\frac{|V|^{2a}}{W^{a-q}}\right)^{1/a}\\
 &\lesssim K\left((\kappa_0^{a/2}K)^{-2(a-1)(q-1)/a}
       +\sigma^{(q-1)(a-1)/(a(3-a))}\right).
\end{align*}
All constants here are independent of $\sigma$. In particular
the lower bound on $s/s_*$ was fixed before the partition.
To balance the two terms and absorb the loss in the higher moment
estimate, take
\[
 \sigma=(\kappa_0^{a/2}K)^{-2(3-a)},\qquad
 \varepsilon=\frac{(q-1)(A-a)}{2da(3-a)} .
\]
Recall that $\kappa_0^{a/2}K>2$. Since $M\lesssim_d\sigma^{-d}$,
we have
\[
 M^{a\varepsilon/(2A)}\lesssim(\kappa_0^{a/2}K)^\delta,\qquad
 \frac{2(a-1)(q-1)}{a}\vartheta=2\delta .
\]
Using \eqref{xyz} with $Y$ in place of $T_U$ and the estimate for
the higher moment of $U$ now gives
\[
 \int\frac{|UV|^a}{W^{a-q}}
 \lesssim_\varepsilon K M^{a\varepsilon/(2A)}
               (\kappa_0^{a/2}K)^{-2\delta}
 \lesssim K(\kappa_0^{a/2}K)^{-\delta}.
\]
The triangle inequality over the colors and homogeneity finish
the proof.
\end{proof}

\begin{proof}[Proof of Theorem~\ref{main}]
Since $d\geq2$ and $2<p<2+4/d$, we have $1<p/2<1+2/d\leq2$.
Take $q=a=p/2$ in Proposition~\ref{uniform}. The weights disappear
and $\mu_i=\|f_i\|_p^2$. Taking $p$th roots in \eqref{ineq}
gives \eqref{decoupling}.
\end{proof}

\section{Strichartz estimates on flat tori and waveguides}\label{sec:torus}

\subsection{The periodic estimate}
For $r>0$ put $A_r=\{k\in\mathbb Z^d:|G^{1/2}k|\leq r\}$, so that
$|A_1|=M_G$. We use the elementary bound
\begin{equation}\label{ellipsoid-count}
 |A_{Lr}|\leq \lceil2L\rceil^d|A_r|,\qquad L\geq1.
\end{equation}
Indeed, partition $A_{Lr}$ into residue classes modulo $\lceil2L\rceil$.
In each nonempty class subtract one of its elements and divide by
$\lceil2L\rceil$. This maps the class injectively into $A_r$.

\begin{proof}[Proof of Corollary~\ref{cor:torus}]
A change of phases reduces the proof to $I=[0,1]$. Group the
frequencies according to the half-open unit cubes $Q$ containing
$G^{1/2}k$. Denote the corresponding partial sums by $F_Q$.
Subtracting one index of a group maps it injectively into
$A_{\sqrt d}$. Thus each group contains $O_d(\min\{N,M_G\})$
nonzero coefficients by \eqref{ellipsoid-count}.

We use the localization in the proof of
\cite[Theorem~2.4]{BD15} after the linear change of variables
determined by $G^{1/2}$. Take nonzero Schwartz functions $\eta,\psi$
on $\R^d,\R$ with Fourier supports in the unit balls and $|\psi|\geq1$
on $[0,1]$. Choose $R\geq1$ so that $|G^{1/2}k|\leq R-1$ on the
support. For fixed $y$ apply Theorem~\ref{main}, after reflecting
time, to the functions
\[
 \eta(x/R)\psi(t)F_Q(y+G^{1/2}x,t).
\]
Indeed the reflected supports satisfy
\[
 |\xi-G^{1/2}k|\leq R^{-1},\qquad
 \big|\tau-|\xi|^2\big|\leq 1+2|G^{1/2}k|/R+R^{-2}\leq4 ,
\]
so each group lies in a cap of width one. For $d=1$ and $p<4$
use Proposition~\ref{uniform}. At $p=4$ in dimension one apply
Plancherel to the square and use the bounded overlap proved in
Subsection~\ref{sec:base}.

Take the $L^p$ norm in $y$ and move the square sum outside this norm
by Minkowski's inequality. Translation invariance in $y$ allows us
to cancel $R^{d/p}\|\eta\|_p$ on both sides, yielding
\[
 \left\|\sum_Q F_Q\right\|_{L^p(\T^d\times[0,1])}
 \lesssim_{p,d}
 \left(\sum_Q\|\psi F_Q\|_{L^p(\T^d\times\R)}^2\right)^{1/2}.
\]
At each $t$, Parseval and Cauchy--Schwarz give
\[
 \|F_Q(\cdot,t)\|_{L^p(\T^d)}
 \lesssim_d \min\{N,M_G\}^{1/2-1/p}
      \left(\sum_{G^{1/2}k\in Q}|a_k|^2\right)^{1/2}
\]
by interpolation between $2$ and $\infty$. This proves \eqref{strichartz}.

For the lower bound take the largest dyadic $r\leq1$ with $|A_r|\leq N$.
Since $G$ is positive definite, $A_r=\{0\}$ for sufficiently small $r$.
By maximality and \eqref{ellipsoid-count},
\[
 |A_r|\sim_d\min\{N,M_G\},\qquad |A_r+A_r|\leq |A_{2r}|\leq4^d|A_r|.
\]
Take $a_k=\ind_{A_r}(k)$ and write $F$ for the resulting sum.
For $0\leq t\leq1/16$ each summand in the Fourier coefficient of
$F(\cdot,t)^2$ at $u$ has real part at least $\cos(\pi/4)$.
Hence Parseval and Cauchy--Schwarz give
\[
 \int_{\T^d}|F(y,t)|^4\,\mathrm{d}y
 \gtrsim\sum_{u\in A_r+A_r}\#\{(k,\ell)\in A_r^2:k+\ell=u\}^2
 \geq \frac{|A_r|^4}{|A_r+A_r|}\gtrsim_d |A_r|^3 .
\]
Since $p\leq4$ and $|F|\leq|A_r|$, the $p$th moment is at least
$c_d|A_r|^{p-1}$ throughout this interval. Dividing the space-time norm
by $|A_r|^{1/2}$ gives the claimed lower bound.
\end{proof}

\subsection{Adding the Euclidean variables}
For the standard metric Yang~\cite[Theorem~3.1]{Yang26} compared
the two optimal constants for each bound on the number of periodic
modes. We follow the proof of \cite[Lemma~3.7]{Yang26}, keeping
track of $G$ in the initial periodic estimate.
\begin{proof}[Proof of Corollary~\ref{cor:waveguide}]
Fix a set of $N$ periodic frequencies. We prove by induction on
$0\leq j\leq d_1$ the following estimates for every interval $J$
of length $0<|J|\leq1$.
At $j=0$ we interpret $\ell^{d/j}(\mathbb Z)$ as $\ell^\infty(\mathbb Z)$.
\begin{align}
 \|U_j(t)f\|_{L^p(J\times X_j)}
 &\lesssim_{d_1,d_2}|J|^{(d_1-j)/(pd)}
       \min\{N,M_G\}^{1/(d+2)}\|f\|_2,
       \label{wg-short}\\
 \left\|\left(\int_{[\gamma,\gamma+1)\times X_j}|U_j(t)f|^p
       \right)_\gamma\right\|_{\ell^{d/j}}^{1/p}
 &\lesssim_{d_1,d_2}\min\{N,M_G\}^{1/(d+2)}\|f\|_2 .
       \label{wg-long}
\end{align}
For $j=0$, rescaling $J$ to a unit interval replaces $G$ by
$|J|G$ up to a change of phases. Since $p<2+4/d_2$ and $p\leq4$,
Corollary~\ref{cor:torus} bounds the norm by
\[
 C_{d_1,d_2}|J|^{1/p}\min\{N,M_{|J|G}\}^{1/(d+2)}\|f\|_2.
\]
By \eqref{ellipsoid-count}, $M_{|J|G}\lesssim_{d_2}|J|^{-d_2/2}M_G$.
Since $1/p-d_2/(2(d+2))=d_1/(pd)$, this gives \eqref{wg-short}.
Taking $|J|=1$ gives \eqref{wg-long}.

Suppose the estimates hold for $j-1$. For a bounded nonnegative
time weight $w$ of bounded support, Yang's theorem reduces
$\|w^{1/p}U_j(t)f\|_{L^p(\R\times X_j)}\lesssim_p C_w\|f\|_2$
to showing that
\begin{equation}\label{wg-hyp}
 \int_{I\times X_{j-1}}w(t)|U_{j-1}(t)g|^p
 \leq C_w^p |I|^{1/d}\|g\|_2^p
\end{equation}
for every bounded interval $I$ and $g$ with the prescribed periodic
support. Indeed $(p-2)/4=1/d$. Apply \cite[Theorem~3.3]{Yang26}
to $w^{1/p}U_{j-1}(t)$ on finite-dimensional subspaces of this
support space. The images of a basis admit jointly measurable
representatives by strong continuity of the group. The new
one-dimensional evolution acts on a separate variable. The estimate
for finite sums of tensors extends by density, since convergence in
$L^2$ holds on bounded time intervals.

For \eqref{wg-short} take $w=\ind_J$. Apply \eqref{wg-short} at $j-1$
on $I\cap J$ and use
\[
 |I\cap J|^{(d_1-j+1)/d}\leq |J|^{(d_1-j)/d}|I|^{1/d}.
\]
Thus \eqref{wg-hyp} holds with
$C_w\lesssim_{d_1,d_2}|J|^{(d_1-j)/(pd)}\min\{N,M_G\}^{1/(d+2)}$.

For \eqref{wg-long} take $w=w_\gamma$ on $[\gamma,\gamma+1)$,
where $(w_\gamma)$ is nonnegative and finitely supported with
$\|(w_\gamma)\|_{\ell^{d/(d-j)}}=1$. If $|I|\leq1$, use $w\leq1$
and \eqref{wg-short} at $j-1$. Otherwise at most $3|I|$ unit
intervals meet $I$. Apply H\"older to the weights, the unit-interval
integrals and the indicator of the intervals meeting $I$, with
respective reciprocal exponents
\[
 \frac{d-j}{d},\qquad \frac{j-1}{d},\qquad \frac1d .
\]
In both cases \eqref{wg-hyp} holds with
$C_w\lesssim_{d_1,d_2}\min\{N,M_G\}^{1/(d+2)}$, using
\eqref{wg-long} at $j-1$ in the second case. Duality gives
\eqref{wg-long} at $j$.

At $j=d_1$ this is the finite-support estimate since $q=pd/d_1$.
Approximation by periodic Fourier truncations and Fatou's lemma give
\eqref{wg-endpoint} for general $f$. Conversely, tensor the periodic
example with an $L^2$-normalized Gaussian on $\R^{d_1}$. The $L^p$ norm of its
free evolution is bounded below on $[0,1/16]$. The term $\gamma=0$
alone gives the asserted lower bound, with $N=M_G$ in the
unrestricted case.
\end{proof}

\section*{Acknowledgments}
{\interlinepenalty=10000
Zhiqiang Wan acknowledges support from the National Natural Science
Foundation of China (Grant No.~12341102).
Kailong Yang acknowledges support from the National Natural Science
Foundation of China (Grant Nos.~12301296 and 12371244), the Chongqing
Science and Technology Commission (Grant No.~ncamc2022-msxm04), the
Natural Science Foundation of Chongqing, China (Grant Nos.~
CSTB2024NSCQ-MSX0867 and CSTB2024NSCQ-LZX0139), and the Science and
Technology Research Program of Chongqing Municipal Education
Commission (Grant No.~KJZD-K202400505).\par}

\section*{Statements and Declarations}
\noindent\textbf{Use of generative artificial intelligence.}
ChatGPT was used to
discuss mathematical ideas, explore possible proof strategies, and
assist in preparing and revising the manuscript, including
preliminary checks of mathematical arguments. The authors retain
full responsibility for the independent verification of the
mathematical statements and proofs and for the accuracy and
integrity of the work.

\end{document}